\documentclass[a4paper,11pt,reqno]{amsart}
\usepackage[left=2cm,right=2cm,top=2.25cm,bottom=2.25cm]{geometry}

\usepackage{amsmath,mathtools,amsthm,amssymb,amsfonts}
\usepackage{etoolbox}
\usepackage[numbers,sort&compress]{natbib}
\usepackage{mathrsfs}
\usepackage{bm}
\usepackage{microtype}
\usepackage[colorlinks,linkcolor=blue,anchorcolor=blue,citecolor=green]{hyperref}
\usepackage{enumerate}
\usepackage{indentfirst}
\numberwithin{equation}{section}

\newcommand{\ud}{\mathrm{d}}

\newcommand{\R}{\mathbb R}
\newcommand{\dd}{\,\mathrm{d}x}

\DeclareMathOperator*{\esssup}{ess\,sup}

\newtheorem{thm}{Theorem}[section]
\newtheorem{lem}{Lemma}[section]

\newtheorem{defi}{Definition}[section]

\makeatletter

\newcommand{\Rmnum}[1]{\expandafter\@slowromancap\romannumeral #1@}
\makeatother

\allowdisplaybreaks[1]

\title[Regularity criteria for 3D MHD--Boussinesq equations]{Regularity criteria for 3D incompressible magnetohydrodynamics--Boussinesq equations}

\author{Yeyao Hu}
\author{Weiran Mei}
\author{Zijian Wu}
\author{Xi Zhang}

\address[Y. Hu]{School of Mathematics and Statistics, HNP-LAMA, Central South University, Changsha, Hunan 410083, P. R. China}
\email{huyeyao@gmail.com}

\address[W. Mei]{School of Mathematics and Statistics, HNP-LAMA, Central South University, Changsha, Hunan 410083, P. R. China}
\email{meiweiran26@163.com}

\address[Z. Wu]{School of Mathematics and Statistics, Hunan University of Science and Technology, Xiangtan, Hunan 411201, P. R. China}
\email{wuzijian\_math@163.com}

\address[X. Zhang]{School of Mathematics, Changsha University, Changsha, Hunan 410022, P. R. China}
\email{xizhangmath@163.com}

\begin{document}

\begin{abstract}
This paper investigates the conditional regularity of weak solutions to the 3D
incompressible magnetohydrodynamics--Boussinesq (MHD--Boussinesq) equations. We
first establish a Serrin-type regularity criterion in terms of a complete
directional derivative $\partial_m u$ of the velocity field, with $\partial_3 u$
serving as a canonical representative case. The proof accounts for the work done
by the buoyancy force and exploits a structural cancellation among the
higher-order magnetic coupling terms to close the full $H^1$ a priori estimate.
Our second main result provides an anisotropic regularity criterion involving
three prescribed entries of the velocity gradient tensor---specifically, one
chosen partial derivative for each velocity component---imposed simultaneously.
Each entry is measured in an anisotropic mixed Lebesgue norm whose inner
integration variable aligns with the corresponding differentiation direction.
The proof proceeds through sequential estimates for the horizontal gradients,
the full gradients, and the admissible scaling exponents, incorporating both the
Lorentz coupling and the thermal buoyancy contributions throughout.
\end{abstract}

\maketitle
\vspace{4mm}

\section{Introduction}\label{intro}
In this paper, we consider the Cauchy problem for the three-dimensional (3D)
incompressible magnetohydrodynamics--Boussinesq (MHD--Boussinesq) equations in
$\mathbb R^3\times[0,\infty)$:
\begin{equation}\label{1.1}
\left\{
\begin{aligned}
 &\partial_tu-\nu\Delta u+u\cdot\nabla u+\nabla\pi
       =b\cdot\nabla b+g\theta e_3,\\
 &\partial_tb-\eta\Delta b+u\cdot\nabla b=b\cdot\nabla u,\\
 &\partial_t\theta-\kappa\Delta\theta+u\cdot\nabla\theta=0,\\
 &\operatorname{div}u=0,\qquad\operatorname{div}b=0,
\end{aligned}\right.
\end{equation}
supplemented with the initial data
\[
 (u,b,\theta)|_{t=0}=(u_0,b_0,\theta_0)\quad\text{on }\mathbb R^3.
\]
Here the unknowns $u=(u_1,u_2,u_3)$, $b=(b_1,b_2,b_3)$, $\theta$, and $\pi$
denote the fluid velocity field, the magnetic field, the scalar temperature
fluctuation, and the scalar pressure, respectively. The constant $g>0$
represents the gravitational acceleration, while the positive constants $\nu$,
$\eta$, and $\kappa$ denote the kinematic viscosity, magnetic diffusivity, and
thermal diffusivity, respectively. Throughout this paper, $e_3=(0,0,1)$ denotes
the unit vector in the vertical direction. We retain arbitrary positive values
for the three diffusion coefficients and set
\[
 \mu=\min\{\nu,\eta,\kappa\}>0.
\]
Unless otherwise specified, generic constants appearing in the subsequent
estimates may depend on $\nu$, $\eta$, $\kappa$, and $g$.

\par
The MHD--Boussinesq system \eqref{1.1} models the convection of an
incompressible, electrically conducting fluid driven simultaneously by thermal
buoyancy and the Lorentz force induced by a magnetic field. Closely related
magnetic Rayleigh--B\'enard models describe a viscous, electrically conducting
fluid confined between horizontal plates in the presence of a vertical magnetic
field. The interplay between thermal instability and magnetic damping has long
motivated analytical studies of nonlinear stability and convective motion in
such configurations; see, for instance, \cite{mulone2003necessary,treve1982energy}.
Whereas layer models incorporate boundary conditions and prescribed background
temperature profiles, our focus here is on the boundary-free Cauchy problem in
$\mathbb R^3$. For general mathematical background on fundamental models in
incompressible fluid dynamics, we refer the reader to the monographs
\cite{marchioro2012mathematical,constantin1988navier,galdi2011introduction}.
Notably, system \eqref{1.1} unifies several classical fluid models as special
cases: the incompressible Navier--Stokes equations when $b\equiv0$ and
$\theta\equiv0$, the incompressible MHD equations when $\theta\equiv0$, and the
Boussinesq equations when $b\equiv0$. For the 3D incompressible Navier--Stokes
equations, the global existence of weak solutions satisfying the fundamental
energy inequality
\[
 \|u(t)\|_{L^2}^2+2\nu\int_0^t\|\nabla u(s)\|_{L^2}^2\,\ud s
 \le\|u_0\|_{L^2}^2
\]
goes back to the seminal works of Leray \cite{Leray} in the whole space and
Hopf \cite{Hopf} in bounded domains.

\par
When $b\equiv0$ and $\theta\equiv0$, system \eqref{1.1} reduces to the classical
Navier--Stokes equations, for which the celebrated Prodi--Serrin regularity
criterion \cite{prodi1959teorema,serrin1961interior,serrin1962interior} asserts
that a weak solution on $(0,T)$ with $0<T<\infty$ is regular provided that
\begin{equation}\label{P-S-criterion}
 u\in L^r(0,T;L^s(\mathbb R^3)),\qquad
 \frac2r+\frac3s=1,\qquad 3<s\le\infty;
\end{equation}
for further developments regarding uniqueness, regularity, and the endpoint case
$s=3$, see \cite{lions2001uniqueness,escauriaza2003backward,sohr2012navier,struwe1988partial}.
Condition \eqref{P-S-criterion} guarantees smoothness for positive times and
precludes finite-time blow-up at $t=T$; in particular, when the initial data
belong to $H^1(\mathbb R^3)$, the weak solution coincides with the unique strong
solution on $[0,T]$. Subsequently, Beir\~ao da Veiga \cite{veiga1995new}
established an analogous scaling-invariant criterion in terms of the velocity
gradient:
\begin{equation}\label{V-criterion}
 \nabla u\in L^t(0,T;L^s(\mathbb R^3)),\qquad
 \frac2t+\frac3s=2,\qquad \frac32<s<\infty,
\end{equation}
outside the limiting case $s=3/2$. In view of the incompressibility constraint
$\operatorname{div}u=0$, a natural question is whether \eqref{P-S-criterion} and
\eqref{V-criterion} can be weakened to conditions involving only partial
components of the velocity field or selected entries of its gradient tensor.
Extensive effort has therefore been devoted to regularity criteria formulated in
terms of a single velocity component, a directional derivative, or individual
entries of the Jacobian matrix $\nabla u$. For instance, Penel and Pokorn\'{y}
\cite{penel2004some} showed that an energy weak solution arising from $H^1$
initial data remains regular if a single directional derivative satisfies
\[
 \partial_3u\in L^t(0,T;L^s(\mathbb R^3)),\qquad
 \frac2t+\frac3s\le\frac32,\qquad 2\le s\le\infty.
\]
Complementing criteria that constrain a full directional derivative, Zhou and
Pokorn\'{y} \cite{zhou2010regularity} established regularity conditions
involving only one velocity component, while criteria requiring integrability of
just one of the nine entries of $\nabla u$ were obtained in
\cite{cao2011global_1,guo2019regularity}. Additional component-reduction results
for the Navier--Stokes and related fluid equations can be found in
\cite{cao2010sufficient,cao2010two,chae2007regularity,he2007regularity}.

\par
Setting the magnetic field $b\equiv0$ in \eqref{1.1} yields the Boussinesq
system, a foundational model for buoyancy-driven flows. Local well-posedness and
Beale--Kato--Majda-type blow-up criteria, including results in H\"older spaces,
were established by Chae and Nam \cite{chae1997local} and by Chae, Kim, and Nam
\cite{chae1999local}. In two spatial dimensions, global regularity under partial
dissipation---where either kinematic viscosity or thermal diffusivity vanishes---was
proved independently by Chae \cite{chae2006global} and by Hou and Li
\cite{hou2005global}. Furthermore, global well-posedness for the 2D Boussinesq
equations with anisotropic dissipation has been extensively studied in
\cite{cao2013global,larios2013global,adhikari2011global,danchin2011global}, and
further results on weak-strong uniqueness, bounded domains, and persistence of
regularity under various dissipation hypotheses appear in
\cite{danchin2008theoremes,hu2013regularity,hu2015persistence}. Together, these
works highlight the stabilizing role of dissipation in buoyancy-driven systems.
Throughout the present paper, we work in the fully dissipative regime where the
thermal diffusivity $\kappa$ is strictly positive.

\par
Conversely, setting the temperature fluctuation $\theta\equiv0$ in \eqref{1.1}
recovers the standard incompressible MHD equations governing the coupling
between electrically conducting fluids and magnetic fields. The mathematical
theory of the MHD system has been thoroughly investigated. In two dimensions
with full viscosity and magnetic resistivity, global existence and uniqueness of
strong solutions are classical \cite{duvaut1972inequations,sermange1983some}. In
three dimensions, local well-posedness for strong solutions is likewise well
known \cite{sermange1983some}, whereas global regularity for arbitrary large
initial data remains an outstanding open problem. Consequently, numerous
conditional regularity criteria involving the velocity field, magnetic field,
pressure, or their derivatives have been developed. In two dimensions, global
regularity under mixed partial viscosity and magnetic diffusion was established
in \cite{cao20132d,cao2011global_2}, and fractional dissipation was treated in
\cite{wu2011global}; by contrast, the evolution of current sheets in ideal
incompressible magnetic fluids is examined in \cite{cordoba2000evolution}. In
three dimensions, conditional regularity and partial regularity of suitable weak
solutions were investigated by He and Xin \cite{he2005regularity,he2005partial}
and by He and Wang \cite{he2007regularity}.

\par
Significant progress has also been achieved on componentwise and directional
regularity criteria for the 3D MHD equations, notably removing or reducing the
conditions imposed on the magnetic field. Specifically,
\cite{cao2010two,jia2012regularity,jia2014regularity} established criteria based
on selected partial derivatives, \cite{guo2021conditional} addressed criteria
involving partial components of the velocity and magnetic fields, and
\cite{jia2023regularity} studied mixed velocity--magnetic gradient tensors,
while directional-derivative criteria were developed in
\cite{lin2012regularity,liu20183d,zhang2014direction}. Motivated by these
advances, the present work investigates conditional regularity for the 3D
incompressible MHD--Boussinesq system \eqref{1.1}, focusing first on a single
complete directional derivative of the velocity field and second on three
simultaneously controlled entries of the velocity gradient tensor. In the latter
setting, the differentiation direction may be chosen independently for each of
the three velocity components. Remarkably, both the magnetic induction equation
and the temperature advection--diffusion equation are controlled within a
unified energy framework without imposing any auxiliary integrability hypotheses
on $b$, $\theta$, or their derivatives.

\par
For the 3D MHD system without thermal coupling, Qian \cite{qian2017anisotropic}
formulated an anisotropic three-entry regularity criterion in terms of
direction-dependent mixed Lebesgue norms under the scaling condition
$2/p+2/\beta\le1$ with $\beta>2$. Our componentwise fiberwise estimate builds
upon this anisotropic interpolation framework while incorporating the thermal
transport equation and the buoyancy forcing into the coupled $H^1$ energy
estimates. The common exponent condition in Theorem~\ref{thm1.2} closes this
coupled energy inequality for both diagonal and off-diagonal choices of the
prescribed entries, including equality in $2/p+2/\beta\le1$.

\par
Over the past two decades, a rich literature has emerged on anisotropic and
component-reduced regularity criteria for incompressible fluid models; see, for
example,
\cite{cao2011global_1,cao2008regularity,kukavica2005one,kukavica2007navier,penel2004some,penel2013improvement,zhou2010regularity,skalak2014regularity}.
For the 3D MHD--Boussinesq system specifically, global well-posedness results
under smallness or structural symmetry assumptions include the non-diffusive
case \cite{Liu-Bian-Pu-2019} and the axisymmetric case with nonzero swirl
\cite{Liu-Yang-2022}. Because global regularity for general large initial data
in three dimensions remains open, our goal here is to establish finite-time
conditional regularity criteria for energy weak solutions. Theorem~\ref{thm1.1}
addresses the case of a complete directional derivative $\partial_m u$, whereas
Theorem~\ref{thm1.2} treats a prescribed triple of velocity-gradient entries
with explicit mixed-norm integration order and endpoint conventions.

\par
Before stating our main theorems, we introduce the functional spaces and
notational conventions used throughout the paper. We denote by
\[
 \nabla_h=(\partial_{x_1},\partial_{x_2})
 \quad\text{and}\quad
 \Delta_h=\partial_{x_1}^2+\partial_{x_2}^2
\]
the horizontal gradient and horizontal Laplacian, respectively, while $\nabla$
and $\Delta$ denote the full spatial gradient and Laplacian in $\mathbb R^3$.
For brevity, we write $\partial_i=\partial_{x_i}$ for $i=1,2,3$.

\par
We use the standard Lebesgue spaces $L^p(\mathbb R^3)$ and Sobolev spaces
$H^k(\mathbb R^3)=W^{k,2}(\mathbb R^3)$. For $1\le p<\infty$ and any nonnegative
integer $k$, their norms are given by
\[
\begin{aligned}
 \|f\|_{L^p(\mathbb R^3)}
 &=\left(\int_{\mathbb R^3}|f(x)|^p\,\ud x\right)^{1/p},\\
 \|f\|_{H^k(\mathbb R^3)}
 &=\left(\sum_{|\gamma|\le k}
                 \|\partial^\gamma f\|_{L^2(\mathbb R^3)}^2\right)^{1/2},
\end{aligned}
\]
with the standard modification via the essential supremum when $p=\infty$.
Unless indicated otherwise, spatial norms are taken over the whole space
$\mathbb R^3$, and we abbreviate $\|f\|_{L^p(\mathbb R^3)}$ by $\|f\|_p$. For
vector- and tensor-valued fields, pointwise moduli are understood in the
Euclidean sense. We also work with anisotropic Lebesgue spaces carrying a
prescribed order of integration. For each coordinate index $m\in\{1,2,3\}$, let
$x_{\perp m}$ denote the pair of spatial coordinates transverse to $x_m$. For
finite exponents $\alpha,\beta\in[1,\infty)$, we define the direction-dependent
mixed norm by
\[
\begin{aligned}
 \|f\|_{\alpha,\beta;m}
 &:=\bigl\|\|f\|_{L^\alpha_{x_m}}\bigr\|_{L^\beta_{x_{\perp m}}}\\
 &=\left(\int_{\mathbb R^2_{x_{\perp m}}}
       \left(\int_{\mathbb R_{x_m}}|f(x)|^\alpha\,\ud x_m\right)^{\beta/\alpha}
          \,\ud x_{\perp m}\right)^{1/\beta},
\end{aligned}
\]
with the corresponding integral replaced by the essential supremum whenever
$\alpha=\infty$ or $\beta=\infty$. In the isotropic case $\alpha=\beta=r$, Fubini's
theorem gives $\|f\|_{r,r;m}=\|f\|_r$. When $\alpha\ne\beta$, however, the order
of integration is tied to the coordinate direction $x_m$ and must be tracked
under any permutation of axes. In Theorem~\ref{thm1.2}, the inner norm for each
entry $\partial_{m_l}u_l$ is always taken with respect to its differentiation
variable $x_{m_l}$, so that the familiar mixed norm
$L^\beta_{x_2,x_3}L^\alpha_{x_1}$ corresponds specifically to the choice
$m_l=1$.

\par
To formulate weak solutions, we set
\[
 \Gamma=\mathcal D_\sigma
 =\bigl\{\varphi\in C_c^\infty(\mathbb R^3;\mathbb R^3):
                         \operatorname{div}\varphi=0\bigr\},
\]
the space of smooth, compactly supported, divergence-free vector fields on
$\mathbb R^3$, and denote by $H$ and $V$ the completions of $\Gamma$ in
$L^2(\mathbb R^3;\mathbb R^3)$ and $H^1(\mathbb R^3;\mathbb R^3)$, respectively.
Since the temperature fluctuation $\theta$ is scalar-valued and subject to no
divergence constraint, the natural state spaces for the full system are the
product spaces
\[
 \mathcal H=H\times H\times L^2(\mathbb R^3),\qquad
 \mathcal V=V\times V\times H^1(\mathbb R^3).
\]
The precise definition of an energy weak solution, incorporating the buoyancy
work in the energy inequality, is given in
Definition~\ref{def:energy-weak-repaired} in Section~\ref{sec:Preliminaries}.

\par
We are now ready to state our main results, beginning with the regularity
criterion involving a single directional derivative of the velocity field.

\begin{thm}\label{thm1.1}
Let $T>0$, $\nu,\eta,\kappa,g>0$, and $U_0=(u_0,b_0,\theta_0)\in\mathcal V$.
Suppose that $U=(u,b,\theta)$ is an energy weak solution to \eqref{1.1} on
$[0,T]$. If there exists a fixed coordinate index $m\in\{1,2,3\}$ such that
\begin{equation}\label{1.4}
 \partial_m u\in L^q(0,T;L^r(\mathbb R^3)),\qquad
 2<r\le\infty,\quad 1\le q\le\infty,\qquad
 \frac2q+\frac3r\le1+\frac1r,
\end{equation}
with the standard convention $1/\infty=0$, then
\[
 U\in C([0,T];\mathcal V)
       \cap L^2(0,T;H^2(\mathbb R^3;\mathbb R^7)),\qquad
 \partial_tU\in L^2(0,T;\mathcal H).
\]
In particular, $U$ is unique within the class of energy weak solutions, is
smooth on $\mathbb R^3\times(0,T]$, and admits a local strong continuation
beyond $t=T$.
\end{thm}
Here $\partial_m u=(\partial_m u_1,\partial_m u_2,\partial_m u_3)$ denotes the
full directional derivative of the velocity vector along $x_m$, with
$\partial_3 u$ corresponding to the vertical case $m=3$. Note that while the
choice of $m$ determines the one-dimensional fibers used in the anisotropic
interpolation, the physical buoyancy force in \eqref{1.1} remains aligned with
the vertical axis $e_3$.

\par
For our second main result, we select one differentiation index
$m_l\in\{1,2,3\}$ for each velocity component $l\in\{1,2,3\}$, fixed
independently of space and time, and impose integrability conditions on all
three velocity-gradient entries $\partial_{m_1}u_1$, $\partial_{m_2}u_2$, and
$\partial_{m_3}u_3$ simultaneously. An index choice with $m_l=l$ corresponds to
a diagonal entry of $\nabla u$, whereas $m_l\ne l$ corresponds to an
off-diagonal entry.

\begin{thm}\label{thm1.2}
Let $(u_0,b_0,\theta_0)\in\mathcal V$, and let $(u,b,\theta)$ be an energy weak
solution to the Cauchy problem \eqref{1.1} in $\mathbb R^3\times[0,T]$ with
$T>0$. Fix exponents $2\le p<\infty$ and $1\le\alpha\le\beta\le\infty$, and for
each $l\in\{1,2,3\}$ fix a coordinate index $m_l\in\{1,2,3\}$. Suppose that for
each $l\in\{1,2,3\}$, the entry $\partial_{m_l}u_l$ satisfies the off-diagonal
condition
\begin{equation}\label{1.5}
\begin{aligned}
 &\int_0^T
   \left\|\left\|\partial_{m_l} u_l\right\|_{L^\alpha_{x_{m_l}}}
   \right\|_{L^\beta_{x_{\perp m_l}}}^p\,\ud s\le M,\\
 &\text{with }\quad 1\le\alpha\le\beta,\qquad
  2\le\beta\le\infty,\quad\frac2\beta+\frac2p\le1,
\end{aligned}
\end{equation}
whenever $m_l\ne l$, and satisfies the diagonal condition
\begin{equation}\label{1.6}
\begin{aligned}
 &\int_0^T
   \left\|\left\|\partial_l u_l\right\|_{L^\alpha_{x_l}}
   \right\|_{L^\beta_{x_{\perp l}}}^p\,\ud s\le M,\\
 &\text{with }\quad 1\le\alpha\le\beta,\qquad 2\le\beta\le\infty,\quad\frac2\beta+\frac2p\le1,
\end{aligned}
\end{equation}
whenever $m_l=l$, where $M>0$ is a constant independent of $l$. Then
$(u,b,\theta)$ possesses the same regularity, uniqueness, and continuation
properties as in Theorem~\ref{thm1.1}.
\end{thm}

\noindent\textit{Remarks on the mixed-norm formulation and endpoint regimes.}
The hypotheses in Theorem~\ref{thm1.2} are imposed simultaneously across
all three velocity components $l=1,2,3$. Conditions \eqref{1.5} and \eqref{1.6}
have the same exponent range; the distinction only records whether the chosen
entry is off-diagonal or diagonal. Since $p<\infty$, their common inequality
$2/p+2/\beta\le1$ forces $\beta>2$, and the equality case is included.
The additional $p=\infty$ conclusions, with their stated restrictions, are
discussed separately after the finite-$p$ proof in
Section~\ref{sec:The proof of Theorem 1.2}. Moreover, the mixed norms in
\eqref{1.5}--\eqref{1.6} are aligned with each entry's differentiation variable
$x_{m_l}$ as the inner integration coordinate. When $\alpha\ne\beta$, replacing
these derivative-aligned norms by a single mixed norm with fixed inner variable
$x_1$ (such as $L^\beta_{x_2,x_3}L^\alpha_{x_1}$) for $m_l\ne1$ would alter the
functional space and is not covered by the one-dimensional fiberwise
estimates used here; in the isotropic case $\alpha=\beta$, the two formulations
coincide.

\par
Our investigation is motivated in part by the regularity results of Lin and Du
\cite{lin2012regularity} for the 3D incompressible MHD system and of Qian
\cite{qian2016generalized} for the 3D Navier--Stokes equations. Whereas
\cite{lin2012regularity} treats velocity-magnetic coupling without thermal
effects and \cite{qian2016generalized} studies Navier--Stokes regularity via a
single velocity component, the MHD--Boussinesq system \eqref{1.1} couples the
momentum, induction, and temperature equations simultaneously. While
single-direction derivative criteria for the pure MHD system were previously
studied in \cite{zhang2014direction}, our analysis demonstrates that both the
directional criterion of Theorem~\ref{thm1.1} and the three-entry criterion of
Theorem~\ref{thm1.2} extend to the thermally coupled MHD--Boussinesq system
without requiring additional regularity assumptions on either the magnetic field
$b$ or the temperature $\theta$.

\par
From an analytical standpoint, establishing simultaneous regularity for $u$,
$b$, and $\theta$ requires controlling all five convective and Lorentz
nonlinearities---namely, $u\cdot\nabla u$, $b\cdot\nabla b$, $u\cdot\nabla b$,
$b\cdot\nabla u$, and $u\cdot\nabla\theta$---together with the linear buoyancy
forcing $g\theta e_3$. Already at the $L^2$ level, the energy balance retains
the buoyancy work $g\int_{\mathbb R^3}\theta u_3\,\ud x$, which is closed on
finite time intervals via Gronwall's inequality. At the $H^1$ level, a key
integration-by-parts identity cancels the highest-order magnetic derivatives
against one another, recasting the remaining Lorentz integrals into trilinear
forms in which the undifferentiated factor is always the velocity $u$. Applying
anisotropic Sobolev and Gagliardo--Nirenberg interpolations along the chosen
coordinate fibers, together with H\"older's and Young's inequalities, we absorb
the dissipative contributions into
$\nu\|\Delta u\|_2^2+\eta\|\Delta b\|_2^2+\kappa\|\Delta\theta\|_2^2$. Under the
complete directional-derivative hypothesis of Theorem~\ref{thm1.1}, this yields
a closed differential inequality for the full $H^1$ norm, from which standard
local continuation arguments complete the proof. For Theorem~\ref{thm1.2}, we
decompose each trilinear convective and Lorentz integral componentwise in $u_l$,
apply a one-dimensional fiber estimate along the direction $x_{m_l}$ associated
with $\partial_{m_l}u_l$, and sum over $l=1,2,3$. Because all three components
of $u$ enter the transport and rewritten magnetic terms, all three entries
$\partial_{m_1}u_1$, $\partial_{m_2}u_2$, and $\partial_{m_3}u_3$ must be
controlled simultaneously to render the resulting time coefficient integrable.

\par
The simultaneous coupling among velocity, magnetic field, and temperature also
raises natural questions for future investigation, such as whether analogous
regularity criteria hold under partial or fractional dissipation, or in critical
scaling-invariant spaces involving $b$ or $\theta$. Throughout the present work,
we rely essentially on the strict positivity of all three diffusion coefficients
$\nu,\eta,\kappa>0$.

\par
The remainder of this paper is organized as follows. In
Section~\ref{sec:Preliminaries}, we recall multiplicative Sobolev inequalities,
formulate the definition of energy weak solutions, and prove two auxiliary
anisotropic trilinear estimates. Section~\ref{sec:The proof of Theorem 1.1} is
devoted to the proof of the directional regularity criterion in
Theorem~\ref{thm1.1}. Finally, in Section~\ref{sec:The proof of Theorem 1.2}, we
establish the three-entry regularity criterion of Theorem~\ref{thm1.2} by
sequentially deriving the horizontal-gradient estimate, the full-gradient
estimate, and the time-integrability bound under the common exponent condition,
including its equality case. We then give additional $L^\infty$-in-time
endpoint conclusions.

\section{Preliminaries}\label{sec:Preliminaries}\label{preli}
For the reader's convenience, we first record the multiplicative Sobolev and
Ladyzhenskaya inequalities that will be used repeatedly in the sequel; see
\cite{constantin1988navier,galdi2011introduction,ladyzhenskaya2013boundary}.
For any $2\le s\le6$ and $v\in H^1(\R^3)$, one has
\begin{equation}\label{1.7}
\begin{aligned}
 \|v\|_s
 &\le C_s\|v\|_2^{(6-s)/(2s)}
       \prod_{j=1}^3\|\partial_jv\|_2^{(s-2)/(2s)}\\
 &\le C_s\|v\|_2^{(6-s)/(2s)}
       \|\nabla v\|_2^{3(s-2)/(2s)}.
\end{aligned}
\end{equation}
Similarly, in two spatial dimensions, for any $2\le s<\infty$ and
$G\in H^1(\R^2)$,
\[
 \|G\|_{L^s(\R^2)}
 \le C_s\|G\|_{L^2(\R^2)}^{2/s}
       \|\partial_1G\|_{L^2(\R^2)}^{(1-2/s)/2}
       \|\partial_2G\|_{L^2(\R^2)}^{(1-2/s)/2}.
\]
These multiplicative bounds follow from the standard isotropic Gagliardo--Nirenberg
inequalities via independent coordinate rescalings, where any factor raised to
the zero power is understood as unity. Because $|\partial_j|v||\le|\partial_jv|$
almost everywhere, both inequalities remain valid when applied to the Euclidean
modulus of a vector- or tensor-valued field.

\begin{defi}\label{def:energy-weak-repaired}
Let $U_0=(u_0,b_0,\theta_0)\in\mathcal H$. A triple $U=(u,b,\theta)$ is called
an energy weak solution to \eqref{1.1} on $[0,T]$ if it satisfies the following
three conditions:
\begin{enumerate}[(1)]
 \item $U\in C_w([0,T];\mathcal H)\cap L^\infty(0,T;\mathcal H)
              \cap L^2(0,T;\mathcal V)$, with initial value $U(0)=U_0$;
 \item system \eqref{1.1} holds in the sense of distributions on
 $\R^3\times(0,T)$, tested against divergence-free vector fields for the
 momentum and magnetic induction equations and against scalar test functions for
 the temperature equation;
 \item setting
 \[
 E(t)=\|u(t)\|_2^2+\|b(t)\|_2^2+\|\theta(t)\|_2^2,\qquad
 D(t)=\nu\|\nabla u(t)\|_2^2+\eta\|\nabla b(t)\|_2^2+\kappa\|\nabla\theta(t)\|_2^2,
 \]
 the strong energy inequalities
 \[
 E(t)+2\int_s^tD(\tau)\,\ud\tau
 \le E(s)+2g\int_s^t\int_{\R^3}
                \theta(x,\tau)u_3(x,\tau)\dd\,\ud\tau
 \]
 and
 \[
 \|\theta(t)\|_2^2+2\kappa\int_s^t\|\nabla\theta(\tau)\|_2^2\,\ud\tau
 \le\|\theta(s)\|_2^2
 \]
 hold for $s=0$ and almost every $s\in(0,T)$, and for almost every $t\in(s,T]$.
\end{enumerate}
Pointwise values in time are understood via the weakly continuous representative
in $\mathcal H$.
\end{defi}
Observe that Cauchy--Schwarz and Young's inequality give
$2g\left|\int_{\R^3}\theta u_3\dd\right|\le gE$, so the integral form of
Gronwall's inequality immediately yields $E(t)\le e^{gt}E(0)$ for almost every
$t\in[0,T]$, and weak lower semicontinuity of the $\mathcal H$-norm extends this
bound to all $t\in[0,T]$ without differentiating $E(t)$.

\par
We next establish two anisotropic trilinear inequalities adapted from
\cite{lin2012regularity,qian2016generalized}. Because permuting the differentiation
direction requires a corresponding permutation of the mixed-norm integration
variables, we display the inner and outer integration coordinates explicitly.

\begin{lem}\label{lem2.1}
Suppose that the parameters satisfy
\begin{equation}\label{2.1}
 1\le\alpha,\beta,s,a,\tau\le\infty,\qquad 2<r<\infty,
 \qquad0\le\vartheta\le1,
\end{equation}
and
\begin{equation}\label{2.2}
 \frac1a+\frac1\tau=1-\frac1\beta,\qquad
 \left(1-\frac1\alpha\right)
       \left(\frac1{r-1}+\vartheta\right)=\frac{1-\vartheta}{s}.
\end{equation}
When $\vartheta=0$, we set $\tau=\infty$; when $\vartheta=1$, we set $a=\infty$;
and any factor with a zero exponent is omitted. Whenever an outer Lebesgue
exponent $p$ lies in $(0,1)$, the notation $\|F\|_{L^p}$ stands for the
quasi-norm $(\int |F|^p)^{1/p}$, to which only H\"older's inequality on positive
powers is applied. Then, for any $\phi,f,h\in C_c^\infty(\R^3)$, one has
\begin{equation}\label{2.3}
\begin{aligned}
 \left|\int_{\R^3}\phi f h\dd\right|
 \le{}&C
 \left\|\|\partial_1\phi\|_{L^\alpha_{x_1}}\right\|_{L^\beta_{x_2,x_3}}^{1/r}\\
 &\times\left\|\|\partial_1\phi\|_{L^\alpha_{x_1}}\right\|
             _{L^{\vartheta(r-1)\tau}_{x_2,x_3}}^{\vartheta(r-1)/r}\\
 &\times\left\|\|\phi\|_{L^s_{x_1}}\right\|
             _{L^{(1-\vartheta)(r-1)a}_{x_2,x_3}}^{(1-\vartheta)(r-1)/r}\\
 &\times\|f\|_2^{(r-2)/r}
          \|\partial_2f\|_2^{1/r}\|\partial_3f\|_2^{1/r}\|h\|_2.
\end{aligned}
\end{equation}
Interchanging the roles of $x_1$ and $x_3$ yields the coordinate-permuted bound
\begin{equation}\label{2.4}
\begin{aligned}
 \left|\int_{\R^3}\phi f h\dd\right|
 \le{}&C
 \left\|\|\partial_3\phi\|_{L^\alpha_{x_3}}\right\|_{L^\beta_{x_1,x_2}}^{1/r}\\
 &\times\left\|\|\partial_3\phi\|_{L^\alpha_{x_3}}\right\|
             _{L^{\vartheta(r-1)\tau}_{x_1,x_2}}^{\vartheta(r-1)/r}\\
 &\times\left\|\|\phi\|_{L^s_{x_3}}\right\|
             _{L^{(1-\vartheta)(r-1)a}_{x_1,x_2}}^{(1-\vartheta)(r-1)/r}\\
 &\times\|f\|_2^{(r-2)/r}
          \|\partial_1f\|_2^{1/r}\|\partial_2f\|_2^{1/r}\|h\|_2.
\end{aligned}
\end{equation}
In particular, for $2<r\le3$, choosing $\vartheta=0$, $s=2$, $a=2/(r-1)$,
$\tau=\infty$, and $\alpha=\beta=2/(3-r)$ (with $\alpha=\beta=\infty$ when
$r=3$), inequality \eqref{2.4} specializes to the isotropic estimate
\begin{equation}\label{2.5}
\begin{aligned}
 \left|\int_{\R^3}\phi f h\dd\right|
 \le C\|\partial_3\phi\|_{2/(3-r)}^{1/r}
       \|\phi\|_2^{(r-1)/r}\|f\|_2^{(r-2)/r}
       \|\partial_1f\|_2^{1/r}\|\partial_2f\|_2^{1/r}\|h\|_2.
\end{aligned}
\end{equation}
\end{lem}
\begin{proof}
We present the directional derivation of \eqref{2.3}, which also makes clear why
the inner and outer integration variables must be permuted simultaneously in
\eqref{2.4}. Writing $y=(x_2,x_3)\in\R^2$, we define the one-dimensional fiber
quantities
\[
 D(y)=\|\partial_1\phi(\cdot,y)\|_{L^\alpha(\R)},\qquad
 P(y)=\|\phi(\cdot,y)\|_{L^s(\R)},\qquad
 F(y)=\sup_{x_1\in\R}|\phi(x_1,y)|.
\]
Letting $\alpha'$ denote the H\"older conjugate of $\alpha$, the fundamental
theorem of calculus along the $x_1$-fiber, combined with H\"older's inequality
and the one-dimensional Gagliardo--Nirenberg inequality, yields
\[
\begin{aligned}
 F(y)^r
 &\le r\int_{\R}|\phi(x_1,y)|^{r-1}|\partial_1\phi(x_1,y)|\,\ud x_1
 \le rD(y)\|\phi(\cdot,y)\|_{L^{(r-1)\alpha'}(\R)}^{r-1}\\
 &\le C D(y)^{1+\vartheta(r-1)}P(y)^{(1-\vartheta)(r-1)}.
\end{aligned}
\]
Here the scaling relation in \eqref{2.2} is precisely the one-dimensional
interpolation identity
\[
 \frac{1}{(r-1)\alpha'}=\vartheta\left(\frac1\alpha-1\right)+\frac{1-\vartheta}{s}.
\]
In the endpoint case $\alpha=1$, the elementary bound $F(y)\le D(y)$ suffices:
if $s<\infty$, \eqref{2.2} forces $\vartheta=1$, whereas if $s=\infty$, one
interpolates $F\le D$ directly with $F=P$. At the opposite endpoint
$\alpha=\infty$, the above estimate holds with $\alpha'=1$. Integrating $F(y)^r$
over $y\in\R^2$ and applying H\"older's inequality with the conjugate weights
$1/\beta+1/\tau+1/a=1$ gives
\[
 \|F\|_{L^r_y}^r
 \le C\|D\|_{L^\beta_y}
       \|D\|_{L^{\vartheta(r-1)\tau}_y}^{\vartheta(r-1)}
       \|P\|_{L^{(1-\vartheta)(r-1)a}_y}^{(1-\vartheta)(r-1)},
\]
where the corresponding factor is omitted when $\vartheta=0$ or $\vartheta=1$.
Next, set $G(y)=\|f(\cdot,y)\|_{L^2(\R)}$ and $H(y)=\|h(\cdot,y)\|_{L^2(\R)}$.
Using the fiberwise derivative bounds $\|\partial_jG\|_{L^2(\R^2)}\le\|\partial_jf\|_2$
for $j=2,3$ (justified via regularization at zeros in Lemma~\ref{lem2.2} below),
together with H\"older's inequality for the exponents $1/r+(r-2)/(2r)+1/2=1$ and
the two-dimensional multiplicative Sobolev inequality, we obtain
\[
\begin{aligned}
 \int_{\R^3}|\phi f h|\dd
 &\le\int_{\R^2}F(y)G(y)H(y)\,\ud y\\
 &\le C\|F\|_{L^r(\R^2)}\|f\|_2^{(r-2)/r}
       \|\partial_2f\|_2^{1/r}\|\partial_3f\|_2^{1/r}\|h\|_2,
\end{aligned}
\]
which establishes \eqref{2.3}. Permuting $x_1$ and $x_3$ throughout yields
\eqref{2.4}. Moreover, at the endpoint $\alpha=1$, $\beta=\infty$, one has the
direct $L^\infty$ bound
\[
 \|\phi\|_\infty\le
 \left\|\|\partial_1\phi\|_{L^1_{x_1}}\right\|_{L^\infty_{x_2,x_3}},
 \qquad
 \int_{\R^3}|\phi f h|\dd\le\|\phi\|_\infty\|f\|_2\|h\|_2.
\]
Finally, all statements extend to Euclidean moduli of vector and tensor fields
by standard approximation and the smooth modulus regularization detailed in
Lemma~\ref{lem2.2}.
\end{proof}
Note that in \eqref{2.4} the inner integration variable is $x_3$ rather than
$x_1$; only when the spatial norm is isotropic, as in \eqref{2.5}, do the
integration orders become interchangeable. Throughout Lemma~\ref{lem2.1}, we
reserve $\vartheta$ for the interpolation weight and $\tau$ for the transverse
H\"older exponent so as to avoid any notational conflict with the temperature
$\theta$ and the time variable $t$.

\par
For our directional-derivative estimate in Section~\ref{sec:The proof of Theorem 1.1},
let $2<r\le\infty$ and define the associated exponents
\begin{equation}\label{2.7}
 \rho=3-\frac2r,\qquad q_0=\frac2{\rho-2}=\frac{2r}{r-2},
 \qquad \sigma=\frac{2(\rho-1)}{\rho-2}=\frac{4(r-1)}{r-2},
\end{equation}
understood at $r=\infty$ as $\rho=3$, $q_0=2$, and $\sigma=4$.

\begin{lem}\label{lem2.2}
Fix a coordinate index $m\in\{1,2,3\}$, and let $j,k\in\{1,2,3\}\setminus\{m\}$
denote the two remaining distinct indices. Let $2<r\le\infty$ and
$\rho=3-2/r$. For any $f,g,h\in L^2(\R^3)$ satisfying $\partial_mf\in L^r(\R^3)$
and $\partial_jg,\partial_kg\in L^2(\R^3)$, one has
\begin{equation}\label{2.8}
\begin{aligned}
 \int_{\R^3}|fgh|\dd
 \le{}&C_r\|f\|_2^{(\rho-1)/\rho}\|\partial_mf\|_r^{1/\rho}
       \|g\|_2^{(\rho-2)/\rho}\\
 &\times\|\partial_jg\|_2^{1/\rho}
       \|\partial_kg\|_2^{1/\rho}\|h\|_2.
\end{aligned}
\end{equation}
The same inequality holds when $f$, $g$, and $h$ are replaced by the Euclidean
moduli of vector- or tensor-valued fields.
\end{lem}
\begin{proof}
Write $z=x_m\in\R$ and $y=x_{\perp m}\in\R^2$, and define the fiber norms
\[
 F(y)=\esssup_{z\in\R}|f(y,z)|,\qquad
 G(y)=\|g(y,\cdot)\|_{L^2_z},\qquad
 H(y)=\|h(y,\cdot)\|_{L^2_z}.
\]
For almost every $y\in\R^2$, the fiber $z\mapsto f(y,z)$ belongs to $L^2(\R)$
with weak derivative $\partial_mf(y,\cdot)\in L^r(\R)\subset L^1_{\mathrm{loc}}(\R)$,
and therefore admits a locally absolutely continuous representative along with a
sequence $z_n\to-\infty$ such that $f(y,z_n)\to0$. By the chain rule and the
fundamental theorem of calculus,
\begin{equation}\label{dirlem:FTC}
\begin{aligned}
 |f(y,z)|^\rho
 &=\lim_{n\to\infty}
       \bigl(|f(y,z)|^\rho-|f(y,z_n)|^\rho\bigr)\\
 &\le\rho\int_{\R}|f(y,s)|^{\rho-1}
                    |\partial_mf(y,s)|\,\ud s.
\end{aligned}
\end{equation}
Taking the essential supremum in $z$, integrating over $y\in\R^2$, and applying
H\"older's inequality on $\R^3$ with the conjugate exponents $2/(\rho-1)=r/(r-1)$
and $r$ (since $(\rho-1)/2+1/r=1$), we obtain
\begin{equation}\label{2.9}
\begin{aligned}
 \|F\|_{L^\rho(\R^2)}^\rho
 &\le\rho\int_{\R^3}|f|^{\rho-1}|\partial_mf|\dd\\
 &\le\rho\|f\|_2^{\rho-1}\|\partial_mf\|_r,
\end{aligned}
\end{equation}
which at $r=\infty$ reads $\|F\|_{L^3(\R^2)}^3\le3\|f\|_2^2\|\partial_mf\|_\infty$.
In particular, the right-hand side of \eqref{dirlem:FTC} is finite for almost
every $y\in\R^2$.

\par
Next, for each transverse index $\ell\in\{j,k\}$, differentiating the regularized
fiber norm $(G(y)^2+\delta^2)^{1/2}$, applying the Cauchy--Schwarz inequality in
$z$, and passing to the limit $\delta\downarrow0$ yields
\begin{equation}\label{dirlem:fiber-derivative}
 |\partial_\ell G(y)|
 \le\left(\int_{\R}|\partial_\ell g(y,z)|^2\,\ud z\right)^{1/2},
 \qquad
 \|\partial_\ell G\|_{L^2(\R^2)}\le\|\partial_\ell g\|_2.
\end{equation}
By Fubini's theorem, $\|G\|_{L^2(\R^2)}=\|g\|_2$ and $\|H\|_{L^2(\R^2)}=\|h\|_2$.
Setting $s=2\rho/(\rho-2)\in[6,\infty)$, we have the exponent identities
\[
 \frac1\rho+\frac1s+\frac12=1,
 \qquad \frac2s=\frac{\rho-2}{\rho},
 \qquad \frac{1-2/s}{2}=\frac1\rho.
\]
Applying Cauchy--Schwarz in $z$, H\"older's inequality in $y$, and the
two-dimensional multiplicative Sobolev inequality to $G$ on $\R^2_y$, we find
\begin{equation}\label{2.10}
\begin{aligned}
 \int_{\R^3}|fgh|\dd
 &\le\int_{\R^2}F(y)G(y)H(y)\,\ud y
 \le\|F\|_{L^\rho(\R^2)}\|G\|_{L^s(\R^2)}\|H\|_{L^2(\R^2)},\\
 \|G\|_{L^s(\R^2)}
 &\le C_r\|g\|_2^{(\rho-2)/\rho}
       \|\partial_jg\|_2^{1/\rho}\|\partial_kg\|_2^{1/\rho}.
\end{aligned}
\end{equation}
Combining \eqref{2.9} and \eqref{2.10} gives \eqref{2.8}. Finally, for vector-
or tensor-valued fields $w$, we apply the scalar inequality to the smooth,
nonnegative $L^2$-integrable regularization
\begin{equation}\label{pre:magnitude}
 R_\delta(w)=\sqrt{|w|^2+\delta^2}-\delta,
 \qquad 0\le R_\delta(w)\le|w|,
 \qquad |\partial_jR_\delta(w)|\le|\partial_jw|,
\end{equation}
and pass to the limit $\delta\downarrow0$ by monotone convergence. Observe that
this fiberwise argument handles the endpoint $r=\infty$ directly without
requiring smooth density in the $L^\infty$ norm topology.
\end{proof}

\section{Proof of Theorem 1.1}
\label{sec:The proof of Theorem 1.1}
\label{pf1.1}

Fix the coordinate index $m\in\{1,2,3\}$ from hypothesis \eqref{1.4}, and let
$j,k\in\{1,2,3\}\setminus\{m\}$ denote the remaining two coordinate directions.
Throughout the proof, $\nabla_h=(\partial_1,\partial_2)$ and
$\Delta_h=\partial_1^2+\partial_2^2$ continue to denote the horizontal operators,
and the buoyancy term remains $g\theta e_3$; the indices $m,j,k$ enter only in
the anisotropic trilinear interpolation of Lemma~\ref{lem2.2}. Let
$U=(u,b,\theta)$ be the maximal local strong solution to \eqref{1.1} issuing from
$U_0\in\mathcal V$, defined on its maximal interval of existence $[0,T_*)$. By
standard local well-posedness theory and the blow-up alternative in $\mathcal V$,
\begin{equation}\label{eq:continuation-framework}
\begin{aligned}
 U&\in C([0,T_*);\mathcal V)
       \cap L^2_{\mathrm{loc}}([0,T_*);H^2(\mathbb R^3;\mathbb R^7)),\\
 T_*<\infty&\quad\Longrightarrow\quad
       \limsup_{t\uparrow T_*}\|U(t)\|_{\mathcal V}=\infty.
\end{aligned}
\end{equation}
By weak--strong uniqueness for the MHD--Boussinesq system, $U$ coincides with the
given energy weak solution on $[0,\min\{T,T_*\})$, so hypothesis \eqref{1.4} is
valid for $U$ on $[0,\min\{T,T_*\})$. All a priori estimates derived below hold
uniformly on compact subintervals of $[0,\min\{T,T_*\})$, where spatial
integrations by parts are justified on $(0,\min\{T,T_*\})$ via standard parabolic
regularization and the pressure terms are eliminated by the Leray projection,
while continuity in $\mathcal V$ allows passage to $t=0$.

\par
To streamline notation, we define the energy and dissipation functionals
\begin{equation}\label{dir:levels}
\begin{aligned}
 E(t)&=\|u(t)\|_2^2+\|b(t)\|_2^2+\|\theta(t)\|_2^2,\\
 Y(t)&=\|\nabla u(t)\|_2^2+\|\nabla b(t)\|_2^2
       +\|\nabla\theta(t)\|_2^2,\\
 Z(t)&=\|\Delta u(t)\|_2^2+\|\Delta b(t)\|_2^2
       +\|\Delta\theta(t)\|_2^2,
\end{aligned}
\end{equation}
and, recalling $\mu=\min\{\nu,\eta,\kappa\}>0$, set
\begin{equation}\label{dir:weighted-dissipation}
\begin{aligned}
 \mathcal D_0&=\nu\|\nabla u\|_2^2+\eta\|\nabla b\|_2^2
                  +\kappa\|\nabla\theta\|_2^2\ge\mu Y,\\
 \mathcal D_1&=\nu\|\Delta u\|_2^2+\eta\|\Delta b\|_2^2
                  +\kappa\|\Delta\theta\|_2^2\ge\mu Z.
\end{aligned}
\end{equation}
Taking the $L^2$ inner product of the three equations in \eqref{1.1} with $u$,
$b$, and $\theta$, respectively, we see that the convective terms and the
pressure gradient vanish by $\operatorname{div}u=0$, while the Lorentz coupling
terms cancel upon integrating by parts and using $\operatorname{div}b=0$:
\begin{equation}\label{dir:basic-cancel}
\begin{aligned}
 \int_{\mathbb R^3}(b\cdot\nabla)b\cdot u\,\mathrm dx
 &=-\sum_{i,a=1}^3\int_{\mathbb R^3}
       \bigl[b_i(\partial_ab_a)u_i+b_i b_a\partial_au_i\bigr]\,\mathrm dx\\
 &=-\int_{\mathbb R^3}(b\cdot\nabla)u\cdot b\,\mathrm dx.
\end{aligned}
\end{equation}
Summing the three identities gives the basic $L^2$ energy balance
\begin{equation}\label{dir:energy-id}
 \frac12E'(t)+\mathcal D_0(t)
 =g\int_{\mathbb R^3}\theta u_3\,\mathrm dx.
\end{equation}
Since $2g\left|\int_{\mathbb R^3}\theta u_3\,\mathrm dx\right|\le gE$, we have
$\frac{\ud}{\ud t}(e^{-gt}E)+2e^{-gt}\mathcal D_0\le0$, which integrates to
\begin{equation}\label{dir:energy-weighted}
 E(t)+2\int_0^t e^{g(t-s)}\mathcal D_0(s)\,\mathrm ds
 \le e^{gt}E(0).
\end{equation}
In particular, setting $K_T=1+e^{gT}E(0)$, we obtain the uniform $L^2$ bounds
\begin{equation}\label{dir:energy-bound}
 \sup_{0\le s\le t}E(s)\le K_T,\qquad
 2\mu\int_0^tY(s)\,\mathrm ds\le K_T.
\end{equation}
In addition, testing the temperature equation alone with $\theta$ yields the
exact conservation-dissipation identity
\begin{equation}\label{dir:theta-energy}
 \|\theta(t)\|_2^2
 +2\kappa\int_0^t\|\nabla\theta(s)\|_2^2\,\mathrm ds
 =\|\theta_0\|_2^2.
\end{equation}
We now proceed in two steps to bound the horizontal gradients and the full
spatial gradients.

\par
\textit{\textbf{Step 1. Estimates for the horizontal gradients.}}
Let us introduce the horizontal gradient energy and dissipation quantities
\begin{equation}\label{dir:horizontal-levels}
\begin{aligned}
 H(t)&=\|\nabla_hu\|_2^2+\|\nabla_hb\|_2^2
                         +\|\nabla_h\theta\|_2^2,\\
 Z_h(t)&=\|\nabla_h\nabla u\|_2^2+\|\nabla_h\nabla b\|_2^2
                         +\|\nabla_h\nabla\theta\|_2^2,\\
 \mathcal D_h(t)&=\nu\|\nabla_h\nabla u\|_2^2
       +\eta\|\nabla_h\nabla b\|_2^2
       +\kappa\|\nabla_h\nabla\theta\|_2^2\ge\mu Z_h(t).
\end{aligned}
\end{equation}
Taking the $L^2$ inner products of the three equations in \eqref{1.1} with
$-\Delta_hu$, $-\Delta_hb$, and $-\Delta_h\theta$, respectively, and summing
the resulting relations gives
\begin{equation}\label{dir:horizontal-identity}
\begin{aligned}
 \frac12H'+\mathcal D_h
 ={}&\int_{\mathbb R^3}(u\cdot\nabla)u\cdot\Delta_hu\,\mathrm dx
      +\int_{\mathbb R^3}(u\cdot\nabla)b\cdot\Delta_hb\,\mathrm dx\\
 &+\int_{\mathbb R^3}(u\cdot\nabla)\theta\,\Delta_h\theta\,\mathrm dx
      +\mathcal M_h-g\int_{\mathbb R^3}\theta\Delta_hu_3\,\mathrm dx,
\end{aligned}
\end{equation}
where the combined horizontal magnetic coupling term is defined by
\begin{equation}\label{dir:horizontal-magnetic-definition}
 \mathcal M_h
 =-\sum_{i,a=1}^3\int_{\mathbb R^3}b_a(\partial_ab_i)\Delta_hu_i\,\mathrm dx
  -\sum_{i,a=1}^3\int_{\mathbb R^3}b_a(\partial_au_i)\Delta_hb_i\,\mathrm dx
 =:\mathcal M_{h,1}+\mathcal M_{h,2}.
\end{equation}
Integrating $\mathcal M_{h,1}$ by parts twice with respect to the horizontal
variables $x_\ell$ ($\ell=1,2$) yields
\begin{equation}\label{dir:horizontal-magnetic-first}
\begin{aligned}
 \mathcal M_{h,1}
 &=\sum_{i,a=1}^3\sum_{\ell=1}^2\int_{\mathbb R^3}
    \bigl[(\partial_\ell b_a)(\partial_ab_i)
          +b_a\partial_\ell\partial_ab_i\bigr]\partial_\ell u_i\,\mathrm dx\\
 &=-\sum_{i,a=1}^3\int_{\mathbb R^3}
          u_i(\Delta_hb_a)(\partial_ab_i)\,\mathrm dx\\
 &\quad-2\sum_{i,a=1}^3\sum_{\ell=1}^2\int_{\mathbb R^3}
          u_i(\partial_\ell b_a)(\partial_\ell\partial_ab_i)\,\mathrm dx
       -\sum_{i,a=1}^3\int_{\mathbb R^3}u_i b_a\partial_a\Delta_hb_i\,\mathrm dx,
\end{aligned}
\end{equation}
where the factor $2$ arises from the Leibniz rule when the second $\partial_\ell$
derivative acts on the product. On the other hand, integrating $\mathcal M_{h,2}$
by parts with respect to $x_a$ and invoking $\operatorname{div}b=0$ gives
\begin{equation}\label{dir:horizontal-magnetic-second}
\begin{aligned}
 \mathcal M_{h,2}
 &=\sum_{i,a=1}^3\int_{\mathbb R^3}
       u_i(\partial_ab_a)\Delta_hb_i\,\mathrm dx
    +\sum_{i,a=1}^3\int_{\mathbb R^3}u_i b_a\partial_a\Delta_hb_i\,\mathrm dx\\
 &=\sum_{i,a=1}^3\int_{\mathbb R^3}u_i b_a\partial_a\Delta_hb_i\,\mathrm dx.
\end{aligned}
\end{equation}
Adding \eqref{dir:horizontal-magnetic-first} and
\eqref{dir:horizontal-magnetic-second}, we see that the third-order magnetic
derivative terms cancel identically, leaving
\begin{equation}\label{dir:horizontal-magnetic-cancel}
\begin{aligned}
 \mathcal M_h
 ={}&-\sum_{i,a=1}^3\int_{\mathbb R^3}u_i(\Delta_hb_a)(\partial_ab_i)\,\mathrm dx\\
 &-2\sum_{i,a=1}^3\sum_{\ell=1}^2\int_{\mathbb R^3}
          u_i(\partial_\ell b_a)(\partial_\ell\partial_ab_i)\,\mathrm dx.
\end{aligned}
\end{equation}
By the pointwise Cauchy--Schwarz inequality and the bound
$|\Delta_hb|\le\sqrt2|\nabla_h\nabla b|$, it follows that
\begin{equation}\label{dir:horizontal-magnetic-bound}
 |\mathcal M_h|
 \le(\sqrt2+2)\int_{\mathbb R^3}|u|\,|\nabla b|\,|\nabla_h\nabla b|\,\mathrm dx.
\end{equation}
Similarly, setting
$\mathcal T_{h,v}=\int_{\mathbb R^3}|u|\,|\nabla v|\,|\nabla_h\nabla v|\,\mathrm dx$
for each field $v\in\{u,b,\theta\}$, every convective integral in
\eqref{dir:horizontal-identity} satisfies
\begin{equation}\label{dir:horizontal-transport}
 \left|\int_{\mathbb R^3}(u\cdot\nabla)v\cdot\Delta_hv\,\mathrm dx\right|
 \le\int_{\mathbb R^3}|u|\,|\nabla v|\,|\Delta_hv|\,\mathrm dx
 \le\sqrt2\,\mathcal T_{h,v},
\end{equation}
where for the scalar field $v=\theta$ the inner product is ordinary
multiplication and the full velocity vector $u$ is retained in the estimate.
Fixing the absolute constant
\begin{equation}\label{dir:detail-nonlinear-constant}
 C_*=2\sqrt3+2\ge2\sqrt2+2,
\end{equation}
we deduce from \eqref{dir:horizontal-identity},
\eqref{dir:horizontal-magnetic-bound}, and \eqref{dir:horizontal-transport} that
\begin{equation}\label{dir:horizontal-nonlinear}
 \frac12H'+\mu Z_h
 \le C_*\sum_{v=u,b,\theta}\mathcal T_{h,v}
       +g\|\theta\|_2\|\Delta_hu\|_2.
\end{equation}

\par
Note that integrating by parts twice in each scalar component $v_a$ of
$v\in H^2(\mathbb R^3)$ yields the standard Calderón--Zygmund $L^2$ Hessian
identities
\begin{equation}\label{dir:hessian}
\begin{aligned}
 \|\Delta v\|_2^2
 &=\sum_a\sum_{\ell,s=1}^3\int_{\mathbb R^3}
       (\partial_\ell^2v_a)(\partial_s^2v_a)\,\mathrm dx\\
 &=\sum_a\sum_{\ell,s=1}^3\|\partial_\ell\partial_sv_a\|_2^2
   =\|\nabla^2v\|_2^2,\\
 \|\Delta_hv\|_2^2
 &=\sum_a\sum_{\ell,s=1}^2\|\partial_\ell\partial_sv_a\|_2^2
   \le\|\nabla_h\nabla v\|_2^2\le\|\Delta v\|_2^2.
\end{aligned}
\end{equation}
Setting $\mathcal T_v=\int_{\mathbb R^3}|u|\,|\nabla v|\,|\nabla^2v|\,\mathrm dx$,
we clearly have $\mathcal T_{h,v}\le\mathcal T_v$. Recall from \eqref{2.7} the
exponents
\begin{equation}\label{dir:exponents}
 \rho=3-\frac2r>2,\qquad
 q_0=\frac2{\rho-2}=\frac{2r}{r-2},\qquad
 \sigma=\frac{2(\rho-1)}{\rho-2}=\frac{4(r-1)}{r-2},
\end{equation}
with $\rho=3$, $q_0=2$, and $\sigma=4$ when $r=\infty$. Using the smooth modulus
regularization from \eqref{pre:magnitude},
\begin{equation}\label{dir:detail-magnitude-regularization}
\begin{aligned}
 R_\delta(w)&=(|w|^2+\delta^2)^{1/2}-\delta,\\
 \partial_\ell R_\delta(w)
 &=\frac{\sum_a w_a\partial_\ell w_a}{(|w|^2+\delta^2)^{1/2}},
 \qquad |\partial_\ell R_\delta(w)|\le|\partial_\ell w|,
\end{aligned}
\end{equation}
so that $0\le R_\delta(w)\uparrow|w|$ as $\delta\downarrow0$, we apply
Lemma~\ref{lem2.2} along the fiber direction $m$ and transverse directions $j,k$
to the triple $(R_\delta(u),R_\delta(\nabla v),R_\delta(\nabla^2v))$, and let
$\delta\downarrow0$ with the aid of \eqref{dir:hessian} to obtain
\begin{equation}\label{dir:triple-bound}
\begin{aligned}
 \mathcal T_v
 &\le C_r\|u\|_2^{(\rho-1)/\rho}\|\partial_m u\|_r^{1/\rho}
       \|\nabla v\|_2^{(\rho-2)/\rho}\\
 &\quad\times\|\partial_j\nabla v\|_2^{1/\rho}
       \|\partial_k\nabla v\|_2^{1/\rho}\|\nabla^2v\|_2\\
 &\le C_r\|u\|_2^{(\rho-1)/\rho}\|\partial_m u\|_r^{1/\rho}
       \|\nabla v\|_2^{(\rho-2)/\rho}
       \|\Delta v\|_2^{(\rho+2)/\rho}.
\end{aligned}
\end{equation}
We now apply the scaled Young inequality
\begin{equation}\label{dir:detail-scaled-young}
 AB\le\varepsilon A^P+\frac1{P'}(P\varepsilon)^{-P'/P}B^{P'},
 \qquad P>1,\quad P'=\frac{P}{P-1},\quad \varepsilon>0,
\end{equation}
with $A=\|\Delta v\|_2^{(\rho+2)/\rho}$ and $B$ equal to the remaining product on
the right-hand side of \eqref{dir:triple-bound}. Observing the exponent relations
\begin{equation}\label{dir:detail-young-power-check}
\begin{aligned}
 P&=\frac{2\rho}{\rho+2},\qquad
 P'=\frac{2\rho}{\rho-2},\qquad \frac1P+\frac1{P'}=1,\\
 \frac{\rho+2}{\rho}P&=2,\qquad
 \frac{\rho-1}{\rho}P'=\sigma,\\
 \frac1\rho P'&=q_0,\qquad
 \frac{\rho-2}{\rho}P'=2,\qquad
 \frac{P'}P=\frac{\rho+2}{\rho-2},
\end{aligned}
\end{equation}
we arrive at
\begin{equation}\label{dir:young}
\begin{aligned}
 \mathcal T_v&\le\varepsilon\|\Delta v\|_2^2
       +C_{r,\varepsilon}\|u\|_2^\sigma
          \|\partial_m u\|_r^{q_0}\|\nabla v\|_2^2,\\
 C_{r,\varepsilon}&=\frac{C_r^{P'}}{P'}
                  (P\varepsilon)^{-(\rho+2)/(\rho-2)}.
\end{aligned}
\end{equation}
At the endpoint $r=\infty$, where $P=6/5$ and $P'=6$, \eqref{dir:young} takes
the explicit form
\begin{equation}\label{dir:detail-young-infinity}
\begin{aligned}
 \mathcal T_v
 &\le C\|u\|_2^{2/3}\|\partial_m u\|_\infty^{1/3}
       \|\nabla v\|_2^{1/3}\|\Delta v\|_2^{5/3}\\
 &\le\varepsilon\|\Delta v\|_2^2
       +C\varepsilon^{-5}\|u\|_2^4\|\partial_m u\|_\infty^2
                                     \|\nabla v\|_2^2.
\end{aligned}
\end{equation}

\par
Given any $\varepsilon>0$, applying \eqref{dir:young} with $\varepsilon/(2C_*)$
in place of $\varepsilon$ and using $\mathcal T_{h,v}\le\mathcal T_v$ along with
\eqref{dir:theta-energy} and \eqref{dir:hessian}, we bound the right-hand side
of \eqref{dir:horizontal-nonlinear} by
\begin{equation}\label{dir:horizontal-absorption}
\begin{aligned}
 C_*\sum_{v=u,b,\theta}\mathcal T_{h,v}
 &\le\frac\varepsilon2Z
       +\widetilde C_{r,\varepsilon}\|u\|_2^\sigma\|\partial_m u\|_r^{q_0}Y,\\
 g\|\theta\|_2\|\Delta_hu\|_2
 &\le\frac\mu4 Z_h+\frac{g^2}{\mu}\|\theta_0\|_2^2,
\end{aligned}
\end{equation}
where $\widetilde C_{r,\varepsilon}=C_*C_{r,\varepsilon/(2C_*)}$. Absorbing
$\frac\mu4Z_h$, multiplying by $2$, and invoking the uniform $L^2$ energy bound
\eqref{dir:energy-bound} yields
\begin{equation}\label{dir:horizontal-ode}
\begin{aligned}
 H'+\mu Z_h
 &\le\varepsilon Z
       +C_{r,\mu,\varepsilon}K_T^{\sigma/2}
          \|\partial_m u\|_r^{q_0}Y+c_0,\\
 c_0&=\frac{2g^2}{\mu}\|\theta_0\|_2^2,
 \qquad C_{r,\mu,\varepsilon}=2\widetilde C_{r,\varepsilon}.
\end{aligned}
\end{equation}
Because the two transverse directions $j,k$ need not both be horizontal when
$m\ne3$, we retain the full second-order dissipation term $\varepsilon Z$ on the
right-hand side. Integrating \eqref{dir:horizontal-ode} over $[0,t]$ gives
\begin{equation}\label{dir:horizontal-integrated}
\begin{aligned}
 H(t)+\mu\int_0^tZ_h(s)\,\mathrm ds
 \le{}&H(0)+\varepsilon\int_0^tZ(s)\,\mathrm ds+c_0t\\
 &+C_{r,\mu,\varepsilon}K_T^{\sigma/2}
       \int_0^t\|\partial_m u(s)\|_r^{q_0}Y(s)\,\mathrm ds,
\end{aligned}
\end{equation}
whose right-hand side will be controlled once we close the full-gradient
estimate in Step~2.

\par
\textit{\textbf{Step 2. Estimates for the full gradients and continuation.}}
Taking the $L^2$ inner products of \eqref{1.1} with $-\Delta u$, $-\Delta b$,
and $-\Delta\theta$, respectively, and noting that the pressure term vanishes by
$\operatorname{div}\Delta u=\Delta\operatorname{div}u=0$, we obtain
\begin{equation}\label{dir:h1-id}
\begin{aligned}
 \frac12Y'+\mathcal D_1
 ={}&\int_{\mathbb R^3}(u\cdot\nabla)u\cdot\Delta u\,\mathrm dx
     +\int_{\mathbb R^3}(u\cdot\nabla)b\cdot\Delta b\,\mathrm dx\\
 &+\int_{\mathbb R^3}(u\cdot\nabla)\theta\,\Delta\theta\,\mathrm dx
     +\mathcal M-g\int_{\mathbb R^3}\theta\Delta u_3\,\mathrm dx,
\end{aligned}
\end{equation}
where the full-gradient magnetic coupling term is given by
\begin{equation}\label{dir:magnetic-definition}
 \mathcal M=-\sum_{i,a=1}^3\int_{\mathbb R^3}b_a(\partial_ab_i)\Delta u_i\,\mathrm dx
             -\sum_{i,a=1}^3\int_{\mathbb R^3}b_a(\partial_au_i)\Delta b_i\,\mathrm dx
 =:\mathcal M_1+\mathcal M_2.
\end{equation}
Repeating the integrations by parts from Step~1, now summed over all three
spatial indices $\ell=1,2,3$, we find
\begin{equation}\label{dir:magnetic-first}
\begin{aligned}
 \mathcal M_1
 ={}&-\sum_{i,a=1}^3\int_{\mathbb R^3}u_i(\Delta b_a)(\partial_ab_i)\,\mathrm dx\\
 &-2\sum_{i,a,\ell=1}^3\int_{\mathbb R^3}
       u_i(\partial_\ell b_a)(\partial_\ell\partial_ab_i)\,\mathrm dx
       -\sum_{i,a=1}^3\int_{\mathbb R^3}u_i b_a\partial_a\Delta b_i\,\mathrm dx,
\end{aligned}
\end{equation}
and, using $\operatorname{div}b=0$,
\begin{equation}\label{dir:magnetic-second}
 \mathcal M_2
 =\sum_{i,a=1}^3\int_{\mathbb R^3}u_i b_a\partial_a\Delta b_i\,\mathrm dx.
\end{equation}
Once again, the third-order magnetic derivative integrals cancel exactly,
yielding
\begin{equation}\label{dir:magnetic-cancel}
\begin{aligned}
 \mathcal M
 ={}&-\sum_{i,a=1}^3\int_{\mathbb R^3}u_i(\Delta b_a)(\partial_ab_i)\,\mathrm dx\\
 &-2\sum_{i,a,\ell=1}^3\int_{\mathbb R^3}
       u_i(\partial_\ell b_a)(\partial_\ell\partial_ab_i)\,\mathrm dx.
\end{aligned}
\end{equation}
Applying the pointwise inequality $|\Delta b|\le\sqrt3|\nabla^2b|$ and the
Cauchy--Schwarz inequality gives
\begin{equation}\label{dir:magnetic-bound}
 |\mathcal M|\le(\sqrt3+2)\mathcal T_b,
\end{equation}
while for each $v\in\{u,b,\theta\}$ the convective terms satisfy
\begin{equation}\label{dir:detail-h1-transports}
 \left|\int_{\mathbb R^3}(u\cdot\nabla)v\cdot\Delta v\,\mathrm dx\right|
 \le\int_{\mathbb R^3}|u|\,|\nabla v|\,|\Delta v|\,\mathrm dx
 \le\sqrt3\mathcal T_v.
\end{equation}
Consequently, with the same constant $C_*=2\sqrt3+2$ defined in
\eqref{dir:detail-nonlinear-constant}, we obtain
\begin{equation}\label{dir:all-nonlinear}
 \frac12Y'+\mu Z
 \le C_*\sum_{v=u,b,\theta}\mathcal T_v
       +g\|\theta\|_2\|\Delta u\|_2,
\end{equation}
where the coefficient $C_*$ accommodates both the magnetic transport term and
the Lorentz term $\mathcal M$ without requiring any structural relation between
$\nu$ and $\eta$. Choosing the Young parameter $\varepsilon_0=\mu/(4C_*)$ in
\eqref{dir:young} gives
\begin{equation}\label{dir:detail-epsilon-choice}
\begin{aligned}
 \varepsilon_0&=\frac{\mu}{4C_*},\\
 C_*\sum_{v=u,b,\theta}\mathcal T_v
 &\le\frac\mu4Z+C_*C_{r,\varepsilon_0}\|u\|_2^\sigma
                         \|\partial_m u\|_r^{q_0}Y,
\end{aligned}
\end{equation}
while the buoyancy term is bounded via \eqref{dir:theta-energy} as
\begin{equation}\label{dir:force-h1}
 g\|\theta\|_2\|\Delta u\|_2
 \le\frac\mu4\|\Delta u\|_2^2+\frac{g^2}{\mu}\|\theta_0\|_2^2
 \le\frac\mu4Z+\frac{c_0}{2}.
\end{equation}
Substituting \eqref{dir:detail-epsilon-choice} and \eqref{dir:force-h1} into
\eqref{dir:all-nonlinear}, absorbing $\frac\mu2Z$ into the left-hand side, and
multiplying by $2$ yields the closed differential inequality
\begin{equation}\label{dir:closed-ode}
\begin{aligned}
 Y'(t)+\mu Z(t)
 &\le C_{r,\mu}K_T^{\sigma/2}\|\partial_m u(t)\|_r^{q_0}Y(t)+c_0,\\
 C_{r,\mu}&=2C_*C_{r,\varepsilon_0}.
\end{aligned}
\end{equation}

\par
Observe now that the scaling condition \eqref{1.4} implies
$2/q\le1-2/r=\rho-2=2/q_0$, and hence $q\ge q_0$. Setting
$d(t)=\|\partial_m u(t)\|_r$ on $[0,T]$, H\"older's inequality in time gives
\begin{equation}\label{dir:time-coefficient}
 \int_0^Td(s)^{q_0}\,\mathrm ds
 \le
 \begin{cases}
 T^{1-q_0/q}\|d\|_{L^q(0,T)}^{q_0},&q_0\le q<\infty,\\
 T\|d\|_{L^\infty(0,T)}^{q_0},&q=\infty,
 \end{cases}
\end{equation}
which is finite across the entire admissible range, including $q=q_0$ and
$r=\infty$ (where $q_0=2$). Define the nonnegative integrable coefficient
$a(t)=C_{r,\mu}K_T^{\sigma/2}d(t)^{q_0}\in L^1(0,T)$ and its primitive
$\mathcal A(t)=\int_0^t a(s)\,\mathrm ds$. For $t<\min\{T,T_*\}$, setting
\begin{equation}\label{dir:detail-augmented-energy}
 W(t)=Y(t)+\mu\int_0^tZ(s)\,\mathrm ds,
\end{equation}
we have $0\le Y(t)\le W(t)$, so \eqref{dir:closed-ode} implies
\begin{equation}\label{dir:detail-gronwall-factor}
\begin{aligned}
 W'&\le aW+c_0,\qquad
 \frac{\mathrm d}{\mathrm dt}(e^{-\mathcal A}W)\le c_0e^{-\mathcal A},\\
 W(t)&\le e^{\mathcal A(t)}
      \left(Y(0)+c_0\int_0^t e^{-\mathcal A(s)}\,\mathrm ds\right)\\
 &\le(Y(0)+c_0T)e^{\mathcal A(T)}.
\end{aligned}
\end{equation}
Applying the same uniform bound to $W(s)$ for every $0\le s\le t$ gives
$\sup_{0\le s\le t}Y(s)\le\sup_{0\le s\le t}W(s)
\le(Y(0)+c_0T)e^{\mathcal A(T)}$. Separately,
$\mu\int_0^tZ(s)\,\mathrm ds\le W(t)\le(Y(0)+c_0T)e^{\mathcal A(T)}$.
Adding these two estimates, we conclude that
\begin{equation}\label{dir:final-h1}
 \sup_{0\le s\le t}Y(s)+\mu\int_0^tZ(s)\,\mathrm ds
 \le2\bigl(Y(0)+c_0T\bigr)e^{\mathcal A(T)}=:C_T.
\end{equation}
This estimate also bounds the right-hand side of the horizontal inequality
\eqref{dir:horizontal-integrated} (and directly implies $H(t)\le Y(t)$ and
$Z_h(t)\le Z(t)$). Combining \eqref{dir:final-h1} with the $L^2$ bound
\eqref{dir:energy-bound} and the Hessian identity \eqref{dir:hessian}, we obtain
\begin{equation}\label{dir:detail-h1-h2-bound}
\begin{aligned}
 \sup_{0\le s\le t}\|U(s)\|_{\mathcal V}^2&\le K_T+C_T,\\
 \int_0^t\|U(s)\|_{H^2}^2\,\mathrm ds
 &\le TK_T+TC_T+\frac{C_T}{\mu}.
\end{aligned}
\end{equation}

\par
Furthermore, for any convective or Lorentz product $(a\cdot\nabla)c$ with
$a\in\{u,b\}$ and $c\in\{u,b,\theta\}$, the three-dimensional Agmon--Sobolev
embedding $H^2(\mathbb R^3)\hookrightarrow L^\infty(\mathbb R^3)$ yields
\begin{equation}\label{dir:detail-nonlinearity-time-space}
\begin{aligned}
 \int_0^t\|(a\cdot\nabla)c\|_2^2\,\mathrm ds
 &\le\sup_{0\le s\le t}\|\nabla c(s)\|_2^2
                 \int_0^t\|a(s)\|_\infty^2\,\mathrm ds\\
 &\le C\sup_{0\le s\le t}\|c(s)\|_{H^1}^2
                 \int_0^t\|a(s)\|_{H^2}^2\,\mathrm ds<\infty.
\end{aligned}
\end{equation}
Denoting by $\mathbb P$ the Leray projection onto $H$, we may rewrite system
\eqref{1.1} in evolutionary form as
\begin{equation}\label{dir:detail-time-derivatives}
\begin{aligned}
 \partial_tu
 &=\nu\Delta u-\mathbb P\bigl((u\cdot\nabla)u-(b\cdot\nabla)b\bigr)
                  +g\mathbb P(\theta e_3),\\
 \partial_tb&=\eta\Delta b-(u\cdot\nabla)b+(b\cdot\nabla)u,\\
 \partial_t\theta&=\kappa\Delta\theta-(u\cdot\nabla)\theta.
\end{aligned}
\end{equation}
By \eqref{dir:theta-energy}, \eqref{dir:detail-h1-h2-bound}, and
\eqref{dir:detail-nonlinearity-time-space}, all terms on the right-hand side of
\eqref{dir:detail-time-derivatives} are bounded in $L^2(0,t;\mathcal H)$
independently of $t<\min\{T,T_*\}$, which establishes the uniform bound for
$\partial_tU$ in $L^2(0,t;\mathcal H)$.

\par
Finally, if $T_*\le T$, the uniform $\mathcal V$-norm bound in
\eqref{dir:detail-h1-h2-bound} contradicts the blow-up alternative in
\eqref{eq:continuation-framework}; equivalently, applying local well-posedness
from initial times $t_0<T_*$ sufficiently close to $T_*$ continues the strong
solution beyond $T_*$. Thus $T_*>T$, and weak--strong uniqueness identifies the
given energy weak solution with this strong solution throughout $[0,T]$.
Standard parabolic regularity then ensures continuity in $\mathcal V$ and
smoothness on $\mathbb R^3\times(0,T]$, completing the proof of
Theorem~\ref{thm1.1}.

\section{Proof of Theorem 1.2}\label{sec:The proof of Theorem 1.2}
As in the proof of Theorem~\ref{thm1.1}, we work with the maximal local strong
solution $U=(u,b,\theta)$ on $[0,\min\{T,T_*\})$ and invoke the blow-up
alternative \eqref{eq:continuation-framework}. Fix $0<t<\min\{T,T_*\}$, on which
the fundamental $L^2$ energy bounds \eqref{dir:energy-bound}--\eqref{dir:theta-energy}
hold uniformly. For each velocity component $l\in\{1,2,3\}$, the differentiation
index $m_l\in\{1,2,3\}$ is fixed in advance. Setting
\begin{equation}\label{4.1}
 D_l(s)=\left\|\left\|\partial_{m_l}u_l(s)
                 \right\|_{L^\alpha_{x_{m_l}}}\right\|
                 _{L^\beta_{x_{\perp m_l}}},\qquad
 K_T=1+e^{gT}E(0),
\end{equation}
we see by weak--strong uniqueness that $D_l$ coincides on $[0,\min\{T,T_*\})$
with the corresponding mixed norm of the given energy weak solution. Our
strategy is to estimate the trilinear contribution of each velocity component
$u_l$ along its own fiber direction $x_{m_l}$ before summing over $l=1,2,3$, so
that $D_1$, $D_2$, and $D_3$ enter additively in the final Gronwall coefficient.

\par
Retaining the functional notation $Y,Z,H,Z_h$ from \eqref{dir:levels} and
\eqref{dir:horizontal-levels}, we write for each $v\in\{u,b,\theta\}$
\[
 Y_v=\|\nabla v\|_2^2,\qquad Z_v=\|\Delta v\|_2^2,
 \qquad Z_{h,v}=\|\nabla_h\nabla v\|_2^2,
\]
so that $Y=\sum_vY_v$, $Z=\sum_vZ_v$, and $Z_h=\sum_vZ_{h,v}$, where $\sum_v$
always runs over the three fields $u,b,\theta$. As before, $\nabla_h$ acts in
the horizontal variables $(x_1,x_2)$ and the buoyancy force is $g\theta e_3$,
independently of the choice of $m_l$.

\par
\textit{\textbf{Step 1. Estimates for the horizontal gradients.}}
We begin by establishing a componentwise fiber inequality for each $u_l$.
Throughout the main finite-$p$ proof we have $\beta>2$, since
\eqref{1.5}--\eqref{1.6} give $0<2/p\le1-2/\beta$.
Define the interpolation weights and
transverse exponent by
\begin{equation}\label{4.2}
 \lambda=\frac{2(1-1/\alpha)}{3-2/\alpha},\qquad
 \chi=\frac{1}{3-2/\alpha},\qquad
 \lambda+\chi=1,\qquad
 \frac1\rho=\frac\lambda2+\frac\chi\beta,
\end{equation}
with the convention $1/\infty=0$. Since $\beta>2$ and $\chi\ge1/3>0$, it follows
immediately that
\begin{equation}\label{4.3}
 1-\frac2\rho=\chi\left(1-\frac2\beta\right)>0,
 \qquad 2<\rho\le\infty,
\end{equation}
where the limiting value $\rho=\infty$ occurs solely at the corner $\alpha=1$,
$\beta=\infty$.

\par
Fix $l\in\{1,2,3\}$, write $z=x_{m_l}\in\R$ and $y=x_{\perp m_l}\in\R^2$, and
define the nonnegative fiber functionals on $\R^2_y$:
\[
 F_l(y)=\esssup_{z\in\R}|u_l(z,y)|,\qquad
 P_l(y)=\|u_l(\cdot,y)\|_{L^2_z},\qquad
 Q_l(y)=\|\partial_{m_l}u_l(\cdot,y)\|_{L^\alpha_z}.
\]
By the one-dimensional Gagliardo--Nirenberg inequality along the $z$-fiber,
\begin{equation}\label{4.4}
 F_l(y)\le C_\alpha P_l(y)^\lambda Q_l(y)^\chi,
 \qquad
 0=\frac\lambda2+\chi\left(\frac1\alpha-1\right).
\end{equation}
To see \eqref{4.4} directly without invoking abstract mixed-norm embeddings,
apply the fundamental theorem of calculus along the $z$-fiber to $|u_l|^r$ with
$r=3-2/\alpha$. For $1<\alpha\le\infty$, the conjugate exponent $\alpha'$
satisfies $(r-1)\alpha'=2$, so H\"older's inequality in $z$ yields
\begin{equation}\label{4.5}
 F_l^{3-2/\alpha}
 \le\left(3-\frac2\alpha\right)
       Q_l P_l^{2-2/\alpha},
 \qquad 1<\alpha\le\infty,
\end{equation}
which reduces to $F_l^3\le3Q_lP_l^2$ at $\alpha=\infty$. At $\alpha=1$, any
$L^2(\R)$ fiber admits a sequence tending to zero at infinity, so the
fundamental theorem of calculus directly gives $F_l(y)\le Q_l(y)$, which matches
\eqref{4.4} with $\lambda=0$ and $\chi=1$.

\par
Applying H\"older's inequality on the transverse plane $\R^2_y$ with the
conjugate weights $\rho\lambda/2+\rho\chi/\beta=1$ (omitting any factor with
zero weight), we deduce from \eqref{4.4} that
\begin{equation}\label{4.6}
 \|F_l\|_{L^\rho_y}
 \le C_\alpha\|P_l\|_{L^2_y}^{\lambda}
                    \|Q_l\|_{L^\beta_y}^{\chi}
 =C_\alpha\|u_l\|_2^\lambda D_l^\chi
 =:C_\alpha A_l.
\end{equation}
Notice how the coordinate alignment enters here: $Q_l(y)$ integrates
$\partial_{m_l}u_l$ with respect to $z=x_{m_l}$, and its $L^\beta$ norm is taken
over the transverse plane $y=x_{\perp m_l}$, matching the definition of $D_l$ in
\eqref{4.1}.

\par
Now let $f$ and $h$ be scalar, vector, or tensor fields, and set
$G(y)=\|f(\cdot,y)\|_{L^2_z}$ and $J(y)=\|h(\cdot,y)\|_{L^2_z}$. Denoting by
$j,k\in\{1,2,3\}\setminus\{m_l\}$ the two coordinate indices transverse to
$m_l$, we recall from \eqref{dirlem:fiber-derivative} that
\begin{equation}\label{4.7}
 \|G\|_2=\|f\|_2,\qquad
 \|J\|_2=\|h\|_2,\qquad
 \|\partial_jG\|_2\le\|\partial_jf\|_2,\quad
 \|\partial_kG\|_2\le\|\partial_kf\|_2.
\end{equation}
For $2<\rho<\infty$, applying the Cauchy--Schwarz inequality in $z$, H\"older's
inequality in $y$ with $1/\rho+(\rho-2)/(2\rho)+1/2=1$, and the two-dimensional
multiplicative Sobolev inequality to $G(y)$ gives
\begin{equation}\label{4.8}
\begin{aligned}
 \int_{\R^3}|u_l f h|\dd
 &\le\int_{\R^2}F_l(y)G(y)J(y)\,\ud y
 \le\|F_l\|_{L^\rho_y}\|G\|_{L^{2\rho/(\rho-2)}_y}\|J\|_{L^2_y}\\
 &\le C A_l\|f\|_2^{(\rho-2)/\rho}
       \|\partial_jf\|_2^{1/\rho}
       \|\partial_kf\|_2^{1/\rho}\|h\|_2.
\end{aligned}
\end{equation}
At the endpoint $\rho=\infty$ (which corresponds to $\alpha=1$, $\beta=\infty$),
one has directly $\|u_l\|_\infty\le D_l$, and hence
\begin{equation}\label{4.9}
 \int_{\R^3}|u_l f h|\dd\le D_l\|f\|_2\|h\|_2,
 \qquad \alpha=1,\quad\beta=\infty,
\end{equation}
without appealing to a two-dimensional $H^1\hookrightarrow L^\infty$ embedding.

\par
We now apply \eqref{4.8}--\eqref{4.9} to the horizontal gradient identity.
Testing system \eqref{1.1} with $-\Delta_hu$, $-\Delta_hb$, and
$-\Delta_h\theta$ gives
\begin{equation}\label{4.10}
\begin{aligned}
 \frac12H'+\nu Z_{h,u}+\eta Z_{h,b}+\kappa Z_{h,\theta}
 ={}&\sum_{v=u,b,\theta}
       \int_{\R^3}(u\cdot\nabla)v\cdot\Delta_hv\dd\\
 &+\mathcal M_h-g\int_{\R^3}\theta\Delta_hu_3\dd,
\end{aligned}
\end{equation}
where
\[
 \mathcal M_h=-\sum_{i,j=1}^3\int_{\R^3} b_j\partial_jb_i\Delta_hu_i\dd
              -\sum_{i,j=1}^3\int_{\R^3} b_j\partial_ju_i\Delta_hb_i\dd.
\]
Integrating by parts twice with respect to the horizontal coordinates $x_k$
($k=1,2$) in the first sum and once with respect to $x_j$ in the second sum, and
using $\operatorname{div}b=0$, we obtain
\begin{equation}\label{4.11}
\begin{aligned}
 -\sum_{i,j}\int_{\R^3} b_j\partial_jb_i\Delta_hu_i\dd
 ={}&-\sum_{i,j}\int_{\R^3} u_i(\Delta_hb_j)\partial_jb_i\dd\\
 &-2\sum_{i,j}\sum_{k=1}^2
          \int_{\R^3} u_i\partial_kb_j\partial_{kj}b_i\dd
   -\sum_{i,j}\int_{\R^3} u_i b_j\partial_j\Delta_hb_i\dd,\\
 -\sum_{i,j}\int_{\R^3} b_j\partial_ju_i\Delta_hb_i\dd
 ={}&\sum_{i,j}\int_{\R^3} u_i b_j\partial_j\Delta_hb_i\dd.
\end{aligned}
\end{equation}
The third-order derivative integrals cancel upon summation, leaving
\begin{equation}\label{4.12}
 \mathcal M_h=-\sum_{i,j}\int_{\R^3} u_i(\Delta_hb_j)\partial_jb_i\dd
       -2\sum_{i,j}\sum_{k=1}^2
                     \int_{\R^3} u_i\partial_kb_j\partial_{kj}b_i\dd.
\end{equation}
Using the pointwise bound $|\Delta_hb|\le\sqrt2|\nabla_h\nabla b|$ and summing
over the velocity components $l=1,2,3$, we find
\begin{equation}\label{4.13}
 |\mathcal M_h|
 \le(\sqrt2+2)\sum_{l=1}^3
       \int_{\R^3} |u_l|\,|\nabla b|\,|\nabla_h\nabla b|\dd,
\end{equation}
while expanding each convective term in components similarly gives
\begin{equation}\label{4.14}
 \left|\int_{\R^3}(u\cdot\nabla)v\cdot\Delta_hv\dd\right|
 \le\sqrt2\sum_{l=1}^3
       \int_{\R^3} |u_l|\,|\nabla v|\,|\nabla_h\nabla v|\dd.
\end{equation}
Thus both the convective terms and the Lorentz coupling terms are controlled by
the componentwise integrals
$I_{h,l,v}:=\int_{\R^3} |u_l|\,|\nabla v|\,|\nabla_h\nabla v|\dd$.

\par
Applying \eqref{4.8} with $f=|\nabla v|$ and $h=|\nabla_h\nabla v|$ (justified
via the modulus regularization \eqref{pre:magnitude}), followed by the Hessian
bound \eqref{dir:hessian} and Cauchy--Schwarz / Young's inequality with
exponents $(2,2)$, we obtain
\begin{equation}\label{4.15}
\begin{aligned}
 I_{h,l,v}
 &\le C A_l\|\nabla v\|_2^{(\rho-2)/\rho}
       \|\partial_j\nabla v\|_2^{1/\rho}
       \|\partial_k\nabla v\|_2^{1/\rho}
       \|\nabla_h\nabla v\|_2\\
 &\le C A_l Y_v^{(\rho-2)/(2\rho)}
                Z_v^{1/\rho} Z_{h,v}^{1/2}\\
 &\le\varepsilon Z_{h,v}
       +C_\varepsilon A_l^2
              Y_v^{(\rho-2)/\rho} Z_v^{2/\rho}.
\end{aligned}
\end{equation}
In view of \eqref{4.3}, we introduce the exponents and component weights
\begin{equation}\label{4.16}
\begin{aligned}
 p_0&=\frac{2}{1-2/\beta},\qquad
 \sigma=\frac{4(1-1/\alpha)}{1-2/\beta},\\
 W_l&=A_l^{2\rho/(\rho-2)}
       =\|u_l\|_2^\sigma D_l^{p_0},\qquad
 W=\sum_{l=1}^3W_l,
\end{aligned}
\end{equation}
where $2\rho/(\rho-2)$ is understood as $2$ when $\rho=\infty$. Then \eqref{4.16}
and the $L^2$ energy bound \eqref{dir:energy-bound} imply
\begin{equation}\label{4.17}
 A_l^2Y_v^{(\rho-2)/\rho}Z_v^{2/\rho}
       =(W_lY_v)^{(\rho-2)/\rho}Z_v^{2/\rho},\qquad
 W\le K_T^{\sigma/2}\sum_{l=1}^3D_l^{p_0}.
\end{equation}
Meanwhile, the horizontal buoyancy integral is estimated using
\eqref{dir:theta-energy} as
\begin{equation}\label{4.18}
 g\left|\int_{\R^3}\theta\Delta_hu_3\dd\right|
 \le g\|\theta_0\|_2 Z_{h,u}^{1/2}
 \le\frac\mu4 Z_h+\frac{g^2}{\mu}\|\theta_0\|_2^2.
\end{equation}
Choosing $\varepsilon=\mu/(12C_*)$ in \eqref{4.15} with $C_*=2\sqrt3+2$, so that
$C_*\sum_{l=1}^3\sum_v\varepsilon Z_{h,v}=\frac\mu4Z_h$, and combining
\eqref{4.10}--\eqref{4.18}, we arrive at
\begin{equation}\label{4.19}
 H'+\mu Z_h
 \le C\sum_{l=1}^3\sum_v
       (W_lY_v)^{(\rho-2)/\rho}Z_v^{2/\rho}
        +\frac{2g^2}{\mu}\|\theta_0\|_2^2.
\end{equation}
Integrating \eqref{4.19} over $[0,t]$ and applying H\"older's inequality in time
and over the finite sum with conjugate exponents $\rho/(\rho-2)$ and $\rho/2$
yields
\begin{equation}\label{4.20}
\begin{aligned}
 \sup_{0\le s\le t}H(s)+\mu\int_0^tZ_h(s)\,\ud s
 \le{}&C_T+C
    \left(\int_0^tW(s)Y(s)\,\ud s\right)^{(\rho-2)/\rho}
    \left(\int_0^tZ(s)\,\ud s\right)^{2/\rho},
\end{aligned}
\end{equation}
where for $\rho=\infty$ the second term on the right-hand side is simply
$C\int_0^tW(s)Y(s)\,\ud s$ by \eqref{4.9}. Both integrals on the right-hand side
of \eqref{4.20} are controlled by the full-gradient estimate established in the
next step.

\par
\textit{\textbf{Step 2. Estimates for the full gradients.}}
Testing system \eqref{1.1} with $-\Delta u$, $-\Delta b$, and $-\Delta\theta$
gives the full-gradient identity
\begin{equation}\label{4.21}
\begin{aligned}
 \frac12Y'+\nu Z_u+\eta Z_b+\kappa Z_\theta
 ={}&\int_{\R^3}(u\cdot\nabla)u\cdot\Delta u\dd
     +\int_{\R^3}(u\cdot\nabla)b\cdot\Delta b\dd\\
 &+\int_{\R^3}(u\cdot\nabla)\theta\,\Delta\theta\dd
     +\mathcal M-g\int_{\R^3}\theta\Delta u_3\dd,
\end{aligned}
\end{equation}
where $\mathcal M=-\int_{\R^3}(b\cdot\nabla)b\cdot\Delta u\dd-\int_{\R^3}(b\cdot\nabla)u\cdot\Delta b\dd$.
Integrating by parts as in \eqref{4.11}, now with respect to all three coordinates
$k=1,2,3$, we have
\begin{equation}\label{4.22}
\begin{aligned}
 -\sum_{i,j}\int_{\R^3} b_j\partial_jb_i\Delta u_i\dd
 ={}&-\sum_{i,j}\int_{\R^3} u_i(\Delta b_j)\partial_jb_i\dd\\
 &-2\sum_{i,j,k=1}^3\int_{\R^3} u_i\partial_kb_j\partial_{kj}b_i\dd
   -\sum_{i,j}\int_{\R^3} u_i b_j\partial_j\Delta b_i\dd,\\
 -\sum_{i,j}\int_{\R^3} b_j\partial_ju_i\Delta b_i\dd
 ={}&\sum_{i,j}\int_{\R^3} u_i b_j\partial_j\Delta b_i\dd,
\end{aligned}
\end{equation}
so that the third-order derivative terms cancel:
\begin{equation}\label{4.23}
 \mathcal M=-\sum_{i,j}\int_{\R^3} u_i(\Delta b_j)\partial_jb_i\dd
       -2\sum_{i,j,k=1}^3\int_{\R^3} u_i\partial_kb_j\partial_{kj}b_i\dd.
\end{equation}
Using the pointwise bound $|\Delta b|\le\sqrt3|\nabla^2b|$ and Cauchy--Schwarz
gives
\begin{equation}\label{4.24}
 |\mathcal M|\le(\sqrt3+2)\sum_{l=1}^3
               \int_{\R^3} |u_l|\,|\nabla b|\,|\nabla^2b|\dd,
\end{equation}
and similarly, for each $v\in\{u,b,\theta\}$,
\begin{equation}\label{4.25}
 \left|\int_{\R^3}(u\cdot\nabla)v\cdot\Delta v\dd\right|
 \le\sqrt3\sum_{l=1}^3
              \int_{\R^3} |u_l|\,|\nabla v|\,|\nabla^2v|\dd.
\end{equation}

\par
Setting $I_{l,v}=\int_{\R^3}|u_l|\,|\nabla v|\,|\nabla^2v|\dd$ and applying
\eqref{4.8} with $f=|\nabla v|$ and $h=|\nabla^2v|$ together with the $L^2$
Hessian identity $\|\nabla^2v\|_2=\|\Delta v\|_2=Z_v^{1/2}$ from
\eqref{dir:hessian}, we obtain
\begin{equation}\label{4.26}
\begin{aligned}
 I_{l,v}
 &\le C A_l\|\nabla v\|_2^{(\rho-2)/\rho}
       \|\partial_j\nabla v\|_2^{1/\rho}
       \|\partial_k\nabla v\|_2^{1/\rho}\|\nabla^2v\|_2\\
 &\le C A_l Y_v^{(\rho-2)/(2\rho)}
                    Z_v^{(\rho+2)/(2\rho)}.
\end{aligned}
\end{equation}
We now apply Young's inequality with the conjugate exponents
\begin{equation}\label{4.27}
 r_1=\frac{2\rho}{\rho+2},\qquad
 r_2=\frac{2\rho}{\rho-2},\qquad
 \frac1{r_1}+\frac1{r_2}=1.
\end{equation}
Since \eqref{4.2}--\eqref{4.3} and \eqref{4.16} imply
\begin{equation}\label{4.28}
\begin{aligned}
 \frac{\rho+2}{2\rho}\,r_1&=1,
 &\frac{\rho-2}{2\rho}\,r_2&=1,\\
 \chi r_2&=\frac{2}{1-2/\beta}=p_0,
 &\lambda r_2&=\frac{4(1-1/\alpha)}{1-2/\beta}=\sigma,
\end{aligned}
\end{equation}
each trilinear integral $I_{l,v}$ satisfies
\begin{equation}\label{4.29}
 I_{l,v}\le\varepsilon Z_v
       +C_\varepsilon\|u_l\|_2^\sigma
                        D_l^{p_0}Y_v
       =\varepsilon Z_v+C_\varepsilon W_lY_v.
\end{equation}
Observe that \eqref{4.29} remains valid at the spatial endpoints as well: at
$\alpha=1$, $\beta=\infty$, inequality \eqref{4.9} gives \eqref{4.29} directly
with $p_0=2$, $\sigma=0$, and $r_1=r_2=2$; at $\alpha=\beta=\infty$, one has
$\lambda=2/3$, $\chi=1/3$, $\rho=3$, $p_0=2$, and $\sigma=4$, without requiring
smooth density in $L^\infty$.

\par
Bounding the buoyancy term as in \eqref{dir:force-h1},
\begin{equation}\label{4.30}
 g\left|\int_{\R^3}\theta\Delta u_3\dd\right|
 \le\frac\mu4 Z+\frac{g^2}{\mu}\|\theta_0\|_2^2,
\end{equation}
and choosing $\varepsilon=\mu/(12C_*)$ in \eqref{4.29}, we sum over the nine
pairs $(l,v)$ to find
\[
 C_*\sum_{l=1}^3\sum_v\varepsilon Z_v=\frac\mu4 Z,
 \qquad \sum_{l=1}^3\sum_vW_lY_v=WY.
\]
Absorbing the dissipative terms into the left-hand side of \eqref{4.21} and
multiplying by $2$ yields the closed differential inequality
\begin{equation}\label{4.31}
 Y'+\mu Z\le B(t)Y+c_\theta,
 \qquad B(t)=C_{\mu,\alpha,\beta}K_T^{\sigma/2}
                     \sum_{l=1}^3D_l(t)^{p_0},
 \qquad c_\theta=\frac{2g^2}{\mu}\|\theta_0\|_2^2.
\end{equation}
Note that the sum $\sum_{l=1}^3D_l(t)^{p_0}$ in $B(t)$ requires simultaneous
control of all three entries $\partial_{m_1}u_1$, $\partial_{m_2}u_2$, and
$\partial_{m_3}u_3$.

\par
Provided that $B\in L^1(0,T)$, setting
$\mathcal Y(t)=Y(t)+\mu\int_0^tZ(s)\,\ud s$ in \eqref{4.31} gives
$\mathcal Y'\le B\mathcal Y+c_\theta$, which integrates via Gronwall's
inequality to
\begin{equation}\label{4.32}
\begin{aligned}
 Y(t)+\mu\int_0^tZ(s)\,\ud s
 &\le\left[Y(0)+c_\theta
        \int_0^t\exp\left(-\int_0^sB(\tau)\,\ud\tau\right)\ud s\right]
        \exp\left(\int_0^tB(s)\,\ud s\right)\\
 &\le\bigl[Y(0)+c_\theta T\bigr]
                \exp\left(\int_0^TB(s)\,\ud s\right).
\end{aligned}
\end{equation}
In view of \eqref{4.17}, this bound also ensures $\int_0^tW(s)Y(s)\,\ud s<\infty$
and hence closes the horizontal gradient estimate \eqref{4.20}. Together with
the $L^2$ energy estimate \eqref{dir:energy-bound}, this provides a uniform
bound for $U$ in $L^\infty(0,t;\mathcal V)\cap L^2(0,t;H^2)$ for all
$t<\min\{T,T_*\}$. Exactly as in Section~\ref{sec:The proof of Theorem 1.1},
the continuation principle, weak--strong uniqueness, and the evolutionary system
\eqref{dir:detail-time-derivatives} then yield $T_*>T$,
$U\in C([0,T];\mathcal V)\cap L^2(0,T;H^2)$, $\partial_tU\in L^2(0,T;\mathcal H)$,
and smoothness on $\mathbb R^3\times(0,T]$. Thus it remains only to verify that
$B\in L^1(0,T)$ under the common exponent condition in
\eqref{1.5}--\eqref{1.6}, including equality.

\par
\textit{\textbf{Step 3. The common exponent condition and time integrability.}}
The off-diagonal and diagonal conditions \eqref{1.5}--\eqref{1.6} impose the
same exponent restriction. Since $2\le p<\infty$, this restriction gives
\begin{equation}\label{4.33}
 0<\frac2p\le1-\frac2\beta,
 \qquad 2<\beta\le\infty.
\end{equation}
Recalling the exponent $p_0$ from \eqref{4.16}, we consequently have
\begin{equation}\label{4.34}
 p_0=\frac{2}{1-2/\beta}\in[2,\infty),\qquad
 \frac2p\le1-\frac2\beta=\frac2{p_0},
 \qquad p\ge p_0,
\end{equation}
with $p_0=2$ when $\beta=\infty$. No distinction between $m_l=l$ and
$m_l\ne l$ is needed: the componentwise estimates in Steps~1 and~2 use only
the prescribed entry $\partial_{m_l}u_l$, with its derivative-aligned mixed
norm $D_l$. We now verify time integrability for every $l=1,2,3$, treating the
strict and equality cases separately.

\par
If $p>p_0$, set
\begin{equation}\label{4.35}
 a=\frac{p}{p_0}>1,\qquad
 a'=\frac{p}{p-p_0}>1,\qquad
 \frac1a+\frac1{a'}=1.
\end{equation}
H\"older's inequality in time and the hypothesis on $D_l$ then imply
\begin{equation}\label{4.36}
\begin{aligned}
 \int_0^T D_l(s)^{p_0}\,\ud s
 &\le\left(\int_0^TD_l(s)^{p_0a}\,\ud s\right)^{1/a}
       \left(\int_0^T1^{a'}\,\ud s\right)^{1/a'}\\
 &=\left(\int_0^TD_l(s)^p\,\ud s\right)^{p_0/p}
       T^{1-p_0/p}
 \le M^{p_0/p}T^{1-p_0/p}.
\end{aligned}
\end{equation}
If $p=p_0$, which is precisely the boundary $2/p+2/\beta=1$, the assumption
itself gives
\begin{equation}\label{4.37}
 \int_0^TD_l(s)^{p_0}\,\ud s
 =\int_0^TD_l(s)^p\,\ud s
 \le M
 =M^{p_0/p}T^{1-p_0/p}.
\end{equation}
In particular, this direct argument includes $p=2$, $\beta=\infty$; the spatial
endpoint estimates used in Step~2 remain valid for every allowed $\alpha$,
including $\alpha=1$ and $\alpha=\infty$. Combining the two cases, we obtain
the uniform bound
\begin{equation}\label{4.38}
 \int_0^TD_l(s)^{p_0}\,\ud s
 \le M^{p_0/p}T^{1-p_0/p},
 \qquad l=1,2,3,\qquad p\ge p_0.
\end{equation}
Summing over $l=1,2,3$, we obtain
\begin{equation}\label{4.39}
 \int_0^TB(s)\,\ud s
 \le3C_{\mu,\alpha,\beta}K_T^{\sigma/2}
                    M^{p_0/p}T^{1-p_0/p}<\infty,
\end{equation}
Thus $B\in L^1(0,T)$ throughout the exponent range stated in the theorem.
Substituting \eqref{4.39} into \eqref{4.32} gives a bound uniform for
$t<\min\{T,T_*\}$. The continuation argument at the end of Step~2 therefore
yields $T_*>T$, and taking the supremum in time gives the explicit a priori
bound
\begin{equation}\label{4.40}
\begin{aligned}
 \sup_{0\le s\le T}Y(s)+\mu\int_0^TZ(s)\,\ud s
 \le 2\bigl[Y(0)+c_\theta T\bigr]
   \exp\!\left(3C_{\mu,\alpha,\beta}K_T^{\sigma/2}
                      M^{p_0/p}T^{1-p_0/p}\right).
\end{aligned}
\end{equation}
This completes the proof of Theorem~\ref{thm1.2}.\hfill$\square$

\medskip
\noindent\textit{Additional time-essential-supremum endpoint conclusions
($p=\infty$).}
Theorem~\ref{thm1.2} is stated for finite $p$. We record separately the following
additional conclusions under the same assumptions on the system, initial data,
and energy weak solution, replacing the finite-$p$ integrability hypothesis by
$D_l\in L^\infty(0,T)$ for all $l=1,2,3$. The differentiation indices $m_l$
remain arbitrary fixed choices, and all three entries are controlled
simultaneously.

\par
First, if $1\le\alpha\le\beta\le\infty$ and $\beta>2$, then
$p_0=2/(1-2/\beta)<\infty$ and
\[
 \int_0^T D_l(s)^{p_0}\,\ud s
 \le T\|D_l\|_{L^\infty(0,T)}^{p_0}<\infty,
\]
so $B\in L^1(0,T)$ by \eqref{4.31}. The estimates and continuation argument
above give the same regularity, uniqueness, and continuation conclusions for
every fixed choice of the three differentiation indices.

\par
Second, at the transverse endpoint $\beta=2$, the common inequality
$2/p+2/\beta\le1$ allows only $p=\infty$. The exponent $p_0$ in \eqref{4.16}
is no longer finite, so for $1<\alpha\le2$ we modify the transverse
interpolation as follows. Retaining
$\lambda,\chi>0$ from \eqref{4.2} (since $\alpha>1$), we define
\begin{equation}\label{4.41}
 \frac1{\rho_*}=\frac\lambda4+\frac\chi2,
 \qquad \rho_*=\frac4{1+\chi}>2,
 \qquad 1-\frac2{\rho_*}=\frac\lambda2>0.
\end{equation}
Because the transverse weak derivatives of $P_l(y)=\|u_l(\cdot,y)\|_{L^2_z}$ are
bounded in $L^2(\R^2_y)$ by $\|\nabla_{\perp m_l}u_l\|_2$, the two-dimensional
Ladyzhenskaya inequality on $\R^2_y$ and \eqref{4.4} yield
\begin{equation}\label{4.42}
\begin{aligned}
 \|P_l\|_{L^4_y}
 &\le C\|u_l\|_2^{1/2}
             \|\nabla_{\perp m_l}u_l\|_2^{1/2},\\
 \|F_l\|_{L^{\rho_*}_y}
 &\le C\|P_l\|_{L^4_y}^\lambda\|Q_l\|_{L^2_y}^\chi\\
 &\le C\|u_l\|_2^{\lambda/2}
       \|\nabla_{\perp m_l}u_l\|_2^{\lambda/2}D_l^\chi.
\end{aligned}
\end{equation}
Replacing $\rho$ by $\rho_*$ and $A_l$ by the right-hand side of \eqref{4.42}
in \eqref{4.8} and \eqref{4.26}, and applying Young's inequality with the
conjugate exponent $r_2^*=2/(1-2/\rho_*)=4/\lambda$, we obtain
\begin{equation}\label{4.43}
\begin{aligned}
 I_{l,v}
 \le{}&\varepsilon Z_v
 +C_{\varepsilon,\alpha}\|u_l\|_2^2
       D_l^{4\chi/\lambda}
       \|\nabla_{\perp m_l}u_l\|_2^2Y_v,\\
 \frac{4\chi}{\lambda}&=\frac{2\alpha}{\alpha-1}.
\end{aligned}
\end{equation}
Repeating the summation and absorption steps of Step~2 leads to the differential
inequality $Y'+\mu Z\le B_*(t)Y+c_\theta$ with
\begin{equation}\label{4.44}
 B_*(t)=C_{\mu,\alpha}K_T
   \sum_{l=1}^3D_l(t)^{2\alpha/(\alpha-1)}
             \|\nabla_{\perp m_l}u_l(t)\|_2^2.
\end{equation}
Under the endpoint assumption $M_\infty:=\max_{1\le l\le3}\|D_l\|_{L^\infty(0,T)}<\infty$,
the basic $L^2$ dissipation bound \eqref{dir:energy-bound} ensures that $B_*$ is
integrable on $(0,T)$:
\begin{equation}\label{4.45}
 \int_0^TB_*(t)\,\ud t
 \le C_{\mu,\alpha}K_T M_\infty^{2\alpha/(\alpha-1)}
       \int_0^T\|\nabla u(t)\|_2^2\,\ud t
 \le\frac{C_{\mu,\alpha}K_T^2}{2\mu}
             M_\infty^{2\alpha/(\alpha-1)}<\infty.
\end{equation}
Gronwall's inequality and the same continuation argument therefore establish
the stated regularity, uniqueness, and continuation conclusions for $\beta=2$,
$1<\alpha\le2$, and $p=\infty$, for arbitrary fixed indices $m_1,m_2,m_3$.
In particular, at the isotropic spatial endpoint
$\alpha=\beta=2$, regularity holds whenever $\partial_{m_l}u_l\in L^\infty(0,T;L^2(\R^3))$
for $l=1,2,3$, where the $L^2(\R^3)$ norm is independent of the integration
order. At the extreme corner $\alpha=1$, $\beta=2$, $p=\infty$, one has
$\lambda=0$ and $\rho_*=2$, so the finite Young exponent $4/\lambda$ in
\eqref{4.43} ceases to be available. This corner is not covered by the
additional endpoint conclusions above and is outside the finite-$p$ statement
of Theorem~\ref{thm1.2}.

\end{document}